\documentclass[11pt,a4paper]{article}
\usepackage[british]{babel}
\usepackage[margin=27mm]{geometry}
\usepackage{amsmath,amssymb,amsthm,mathtools,bm}
\usepackage{booktabs,graphicx,caption,subcaption}
\usepackage[authoryear,round,longnamesfirst]{natbib}
\usepackage{enumitem,microtype,setspace,flafter,placeins}
\usepackage{needspace}

\PassOptionsToPackage{pagebackref}{hyperref}
\usepackage[hidelinks]{hyperref}
\renewenvironment{abstract}{\begin{center}\bfseries\abstractname\end{center}\begin{quote}\normalsize}{\end{quote}}
\setlist[enumerate]{itemsep=0.2em,topsep=0.4em}
\newtheorem{theorem}{Theorem}[section]
\newtheorem{proposition}[theorem]{Proposition}

\newtheorem{corollary}[theorem]{Corollary}
\theoremstyle{remark}

\DeclareMathOperator{\tr}{tr}

\DeclareMathOperator{\rank}{rank}
\DeclareMathOperator{\dist}{dist}
\DeclareMathOperator{\argmin}{arg\,min}
\DeclareMathOperator{\argmax}{arg\,max}

\DeclareMathOperator{\KL}{KL}
\newcommand{\R}{\mathbb R}

\newcommand{\ip}[2]{\left\langle#1,#2\right\rangle}
\newcommand{\dd}{\,\mathrm d}
\newcommand{\doi}[1]{\href{https://doi.org/#1}{\nolinkurl{doi:#1}}}

\title{Likelihood estimation of Gaussian mixtures\\with one mode per component}
\author{Hien Duy Nguyen\\[0.35em]
 \small School of Computing, Engineering and Mathematical Sciences,\\
 \small La Trobe University, Bundoora, VIC 3086, Australia\\
 \small Institute of Mathematics for Industry, Kyushu University,\\
 \small Nishi Ward, Fukuoka 819-0395, Japan\\
 \small \href{mailto:h.nguyen5@latrobe.edu.au}{\texttt{h.nguyen5@latrobe.edu.au}}}
\date{}
\begin{document}
\raggedbottom
\maketitle
\begin{abstract}
A Gaussian mixture model can have more modes than components, even when the components share a common covariance matrix. We provide sufficient conditions for exactly one mode per component and locate the modes in disjoint ellipsoids centred at the respective means. A majorisation--minimisation (MM) algorithm allows us to preserve this correspondence during maximum likelihood estimation. Under a constraint qualification, we prove that the MM iterates approach the set of stationary points of the optimisation problem. For independent and identically distributed observations with finite second moments, the constrained maximum likelihood estimators are strongly consistent for the set of population maximisers over a fixed compact parameter space incorporating the modal constraints. We demonstrate our methods in worked examples, simulations, and an applied illustration.
\end{abstract}

{\small\noindent\textbf{Keywords.} Gaussian mixtures, modal clustering, maximum likelihood, majorisation--minimisation.\par}

\section{Introduction}\label{sec:introduction}

Suppose that we fit a mixture of three bivariate Gaussian densities and allocate each observation to its most probable component via the maximum \emph{a posteriori} (MAP) clustering rule. We thus obtain at most three clusters. If we associate a cluster with each mode of the fitted density, however, we may obtain four clusters. An example with three equal covariance matrices is provided in \citet{carreira2003} (cf. \citealp{ray2005}). Conversely, a mixture may have fewer modes than components. For example, it is common for a fitted mixture of two univariate Gaussian densities to be unimodal.

In the classic $\mathtt{iris}$ data set, if we ignore the labels, we have measurements on a sample of flowers from three species, but do not know the species of any particular flower. The number of species might suggest fitting a mixture of three Gaussian densities. Having fitted the mixture, we can ask which component is most likely to have given rise to each observation or which observations are attracted to the same mode of the fitted density. Without a correspondence between modes and components, these are distinct questions. In this work, we seek to match modes to components by imposing constraints on the Gaussian mixture model that permit one mode per component. We can then use the same labels for the components and modes, although the two allocation rules need not yield the same clustering.

\subsection{The correspondence between components and modes}\label{sec:geometry}

Let $K\ge2$ and $p\ge1$ denote the number of components and the dimension of the data, respectively, and write $[K]=\{1,\ldots,K\}$. Unless otherwise indicated, we use the Euclidean norm for vectors and the Frobenius norm for matrices. We consider a Gaussian mixture density of the form
\begin{equation}\label{eq:mixture}
 f_{\bm{\theta}}({\bm{x}})=\sum_{j=1}^K\pi_j\phi_p({\bm{x}};{\bm{\mu}}_j,{\bm{\Sigma}}),
 \qquad {\bm{x}}\in\R^p,
\end{equation}
where $\phi_p(\cdot;{\bm{m}},{\bm{\Sigma}})$ denotes the Gaussian density with mean ${\bm{m}}$ and positive definite covariance matrix ${\bm{\Sigma}}$. Write ${\bm{\theta}}=({\bm{\pi}},{\bm{\mu}},{\bm{\Sigma}})$, where ${\bm{\pi}}=(\pi_1,\ldots,\pi_K)^\top$, $\pi_j>0$, $\sum_{j=1}^{K}\pi_j=1$ and ${\bm{\mu}}=({\bm{\mu}}_1,\ldots,{\bm{\mu}}_K)$ is the $p\times K$ matrix with columns ${\bm{\mu}}_j\in\R^p$.

It is convenient to make a linear change of variables so that each component has the identity covariance matrix ${\bm{I}}_p$. To this end, let ${\bm{U}}$ be the upper triangular matrix with positive diagonal entries satisfying ${\bm{U}}{\bm{\Sigma}}{\bm{U}}^\top={\bm{I}}_p$, and put ${\bm{y}}={\bm{U}}{\bm{x}}$ and ${\bm{v}}_j={\bm{U}}{\bm{\mu}}_j$. We refer to ${\bm{y}}$ and ${\bm{v}}_j$ as the whitened observation and the $j$th whitened mean, respectively. Thus, we can write
\[
 f_{\bm{\theta}}({\bm{x}})=|\det {\bm{U}}|\gamma({\bm{U}}{\bm{x}}),\qquad
 \gamma({\bm{y}})=\sum_{j=1}^K\pi_j\phi_p({\bm{y}};{\bm{v}}_j,{\bm{I}}_p).
\]

Since ${\bm{U}}$ is invertible and $|\det {\bm{U}}|>0$, ${\bm{x}}$ is a local maximum of $f_{{\bm{\theta}}}$ if and only if ${\bm{U}}{\bm{x}}$ is a local maximum of $\gamma$. Furthermore, $\nabla f_{{\bm{\theta}}}({\bm{x}})=|\det {\bm{U}}|{\bm{U}}^\top\nabla\gamma({\bm{U}}{\bm{x}})$, and thus the stationary points also correspond. The inverse image under ${\bm{U}}$ of a ball centred at ${\bm{v}}_j$ is an ellipsoid centred at ${\bm{\mu}}_j$. Thus, in order to locate the modes of $f_{\bm{\theta}}$ in disjoint ellipsoids, it suffices to locate the modes of $\gamma$ in disjoint balls about the whitened means.

To associate a mode with component $j$, we start at ${\bm{v}}_j$ and compute a weighted average of the $K$ whitened means, where the weights are the posterior probabilities of component membership at ${\bm{v}}_j$. Recomputing the probabilities at the new point and repeating the operation, we obtain a sequence of points in the convex hull of the means. This is the Gaussian mean shift iteration with unit bandwidth for the discrete distribution placing mass $\pi_h$ at ${\bm{v}}_h$, $h\in[K]$ \citep{cheng1995,carreira2007}.

Observe that two difficulties arise with this iteration. Firstly, sequences starting at different means may converge to the same mode and, secondly, even if we obtain $K$ distinct modes in this manner, there may be a further mode to which none of the sequences converges.

\subsection{Related work}

The use of probability models to define clusters has a long history. For example, in the population formulation of the single linkage problem studied by \citet{hartigan1981}, the clusters at a given level are the connected components of the corresponding upper level set of the density. In DBSCAN, \citet{ester1996} provide an empirical version of the level set approach by determining whether the neighbourhood of each observation contains sufficiently many observations and by joining neighbouring core observations to form clusters. In modal clustering, however, two concentrations of observations in the same connected component of an upper level set can be distinguished if they give rise to separate modes. A population formulation of modal clustering in terms of the domains of attraction of the modes is provided in \citet{chacon2015}.

For a kernel density estimator, \citet{li2007} use a modal expectation--maximisation (EM) algorithm for clustering. They group observations whose iterates ascend to a common mode. Similarly, we can start a mean shift iteration at each observation and allocate observations to the same cluster if the iterates converge to the same mode \citep{fukunaga1975,cheng1995}. For a Gaussian kernel density estimator, the observations themselves are the component means. Upon replacing the kernel estimator by a fitted Gaussian mixture with a common covariance matrix, we obtain an iteration that averages the fitted means, with weights that depend on the current iterate \citep{carreira2000,carreira2007}.

When a single Gaussian density gives a poor description of a unimodal cluster, it is reasonable to fit several components and subsequently merge them (see, e.g., \citealp{hennig2010,chacon2019,scrucca2021}). In this article, we instead consider the case where a separate mode is required for each of the $K$ Gaussian components and show how to impose this requirement when fitting the mixture and how to exclude further modes.

Several authors have considered unimodality in the construction of a mixture model. In \citet{bartolucci2005}, each component was itself a unimodal mixture of normal densities. Similarly, \citet{tancini2025} grouped Gaussian components to obtain unimodal densities. However, the mixture of the resulting unimodal densities need not have exactly one mode corresponding to each group. Furthermore, prescribing the number of modes of a density, as in \citet{dasgupta2021}, leaves open the question of how to associate these modes with the components of a mixture.

A related problem arises when the modes themselves are the objects of estimation. In \citet{leminh2026}, a Gaussian mixture is used to approximate a Gibbs distribution. As the temperature decreases, the fitted components concentrate about modes of the underlying density. Here, we instead wish to estimate the density of the observations by maximum likelihood, subject to a restriction on the modes of the mixture. Of particular relevance is the approach of \citet{jiang2023}, who imposed a lower bound on the distances between successive means in the EM algorithm for fitting a univariate Gaussian mixture. We also impose separation constraints during estimation, but the required separation depends on the other mixture parameters, since we wish to obtain exactly one mode per component.

On the theoretical side, much of the work on the modes of Gaussian mixtures concerns the largest number of modes that a mixture of $K$ components can have (see, e.g., \citealp{rayren2012,amendola2020,nguyen2026modes,pang2026}). In particular, the case of three components with a common covariance matrix was studied by \citet{okunoKabata2026} and \citet{okaharaKobayashi2026}. For results on the finiteness of the number of modes or critical points, see \citet{wang2026modes}, \citet{amendolaRodriguez2026} and \citet{okuno2026finite}.

For the purpose of estimation, we seek conditions on the mixture parameters that ensure precisely one mode in a neighbourhood of each mean and no modes elsewhere. In \citet[Theorem~4.8]{bozorgnia2026}, conditions were obtained under which Gaussian smoothing of separated classes gives rise to one mode per class. Taking each class to consist of a single point, we obtain a Gaussian mixture.

There are two reasons for requiring one mode per component in the course of estimation. Firstly, the estimate can then be used for either MAP or modal clustering, with a common labelling of components and modes. Secondly, checking the number of modes after fitting an unrestricted mixture gives no indication of how to modify the fit if the requirement is violated. To enforce the restrictions, we derive inequalities in the mixture parameters that can be imposed at every iteration of the fitting algorithm.

In Section~\ref{sec:certificate}, we provide sufficient conditions on the mixture parameters that rule out both difficulties with the mean shift iteration raised in Section~\ref{sec:geometry}. We can verify these conditions without locating any of the modes, which is particularly useful when estimating the mixture parameters. We illustrate the conditions in Section~\ref{sec:examples} and impose them as constraints in maximum likelihood estimation in Section~\ref{sec:fitting}. In Section~\ref{sec:statistics}, we consider the consistency of the estimators and of the corresponding sets of modes, allowing for the possibility that several densities maximise the expected log likelihood. The majorisation--minimisation (MM) algorithm of Section~\ref{sec:algorithm} preserves the correspondence between components and modes at each iteration. We return to the two allocation rules and illustrate their use in Section~\ref{sec:simulations}. Conclusions are drawn in Section~\ref{sec:conclusion}. Proofs and technical results are provided in the appendices.

\section{Sufficient conditions for one mode per component}\label{sec:certificate}

\subsection{The posterior mean and its derivative}

Throughout this section, let ${\bm{X}}$ have density \eqref{eq:mixture}, let $J$ denote the component label, with $\mathbb{P}(J=j)=\pi_j$, and set ${\bm{Y}}={\bm{U}}{\bm{X}}$. We can then write the weighted average of the means in Section~\ref{sec:geometry} as the conditional expectation
\[
 {\bm{T}}({\bm{y}})=\mathbb{E}({\bm{v}}_J\mid {\bm{Y}}={\bm{y}}).
\]
\noindent We shall write ${\bm{V}}({\bm{y}})$ for the corresponding conditional covariance matrix and put $\tau_j({\bm{y}})=\mathbb{P}(J=j\mid {\bm{Y}}={\bm{y}})$. By Bayes' theorem, we have
\begin{align}
 \tau_j({\bm{y}})&=\frac{\pi_j\phi_p({\bm{y}};{\bm{v}}_j,{\bm{I}}_p)}{\gamma({\bm{y}})},&
 {\bm{T}}({\bm{y}})&=\sum_{j=1}^{K}\tau_j({\bm{y}}){\bm{v}}_j,\label{eq:posterior}\\
 {\bm{V}}({\bm{y}})&=\sum_{j=1}^{K}\tau_j({\bm{y}})\{{\bm{v}}_j-{\bm{T}}({\bm{y}})\}\{{\bm{v}}_j-{\bm{T}}({\bm{y}})\}^{\top},\nonumber
\end{align}
from which we obtain $\nabla \tau_j({\bm{y}})=\tau_j({\bm{y}})\{{\bm{v}}_j-{\bm{T}}({\bm{y}})\}$. Upon differentiating $\log\gamma$ and ${\bm{T}}$, it follows that
\begin{equation}\label{eq:derivatives}
 \nabla\log \gamma({\bm{y}})={\bm{T}}({\bm{y}})-{\bm{y}},\qquad
 {\bm{J}}_{\bm{T}}({\bm{y}})={\bm{V}}({\bm{y}}),\qquad
 \nabla^2\log \gamma({\bm{y}})={\bm{V}}({\bm{y}})-{\bm{I}}_p,
\end{equation}
where ${\bm{J}}_{{\bm{T}}}({\bm{y}})$ denotes the Jacobian matrix of ${\bm{T}}$ at ${\bm{y}}$. In particular, the stationary points of $\gamma$ are precisely the fixed points of ${\bm{T}}$. Following \citet{carreira2000} (cf. \citealp{ray2005,carreira2007}), we therefore consider the iteration
\begin{equation}\label{eq:modeiteration} {\bm{y}}^{(l+1)}={\bm{T}}({\bm{y}}^{(l)}),\qquad l=0,1,\ldots.\end{equation}
\noindent Observe that the conditional covariance matrix ${\bm{V}}({\bm{y}})$ occurs twice in \eqref{eq:derivatives}. As the Jacobian matrix of ${\bm{T}}$, it describes, to first order, how the separation of two nearby points changes in one iteration. At a mode ${\bm{y}}$, we note that the gradient of $\log\gamma$ vanishes and its Hessian is negative semidefinite. By the gradient and Hessian identities, it follows that ${\bm{T}}({\bm{y}})={\bm{y}}$ and ${\bm{V}}({\bm{y}})\preceq {\bm{I}}_p$. Here, in the L\"owner ordering, ${\bm{A}}\preceq {\bm{D}}$ means that ${\bm{D}}-{\bm{A}}$ is positive semidefinite.

We first use these two necessary conditions to locate an arbitrary mode. Put
\[
 q=\min(p,K-1),\qquad
 {\bm{\delta}}_{jh}={\bm{v}}_h-{\bm{v}}_j,\qquad d_{jh}=\|{\bm{\delta}}_{jh}\|,
 \qquad D_j=\min_{h\ne j}d_{jh}.
\]

\noindent Since ${\bm{T}}({\bm{y}})$ is a convex combination of the means, each ${\bm{v}}_j-{\bm{T}}({\bm{y}})$ is in the span of ${\bm{v}}_2-{\bm{v}}_1,\ldots,{\bm{v}}_K-{\bm{v}}_1$. It follows from \eqref{eq:posterior} that at most $q$ eigenvalues of ${\bm{V}}({\bm{y}})$ are nonzero. At a mode ${\bm{y}}$, each of these eigenvalues is at most one, and thus
\begin{equation}\label{eq:coarse}
 \tr {\bm{V}}({\bm{y}})\le q,\qquad
 \min_j\|{\bm{y}}-{\bm{v}}_j\|^2\le\sum_{j=1}^{K}\tau_j({\bm{y}})\|{\bm{y}}-{\bm{v}}_j\|^2
 =\tr {\bm{V}}({\bm{y}})\le q,
\end{equation}
where the equality follows from ${\bm{T}}({\bm{y}})={\bm{y}}$ (see Appendix~\ref{app:coarse}, cf. \citealp[Corollary~4]{zickert2022}). Thus, irrespective of the mixing proportions and the separation of the means, every mode lies within distance $\sqrt q$ of at least one mean.

We now wish to bound the displacement of ${\bm{T}}({\bm{y}})$ from ${\bm{v}}_j$ and the conditional covariance matrix ${\bm{V}}({\bm{y}})$ on a ball about ${\bm{v}}_j$. To this end, we first bound the posterior odds of component $h$ relative to component $j$. For $h\ne j$ and $s\ge0$, write
\begin{equation}\label{eq:odds}
 A_{jh}(s)=\frac{\pi_h}{\pi_j}
       \exp\bigl(-d_{jh}^2/2+s d_{jh}\bigr),\qquad s\ge0.
\end{equation}

\noindent If $\|{\bm{y}}-{\bm{v}}_j\|\le s$, then, by \eqref{eq:posterior} and the Cauchy--Schwarz inequality,
\[
 \log\frac{\tau_h({\bm{y}})}{\tau_j({\bm{y}})}
 =\log\frac{\pi_h}{\pi_j}-\frac{d_{jh}^2}{2}+({\bm{y}}-{\bm{v}}_j)^\top{\bm{\delta}}_{jh}
 \le\log A_{jh}(s).
\]
Hence the vector ${\bm{\tau}}({\bm{y}})=(\tau_1({\bm{y}}),\ldots,\tau_K({\bm{y}}))^\top$ belongs to the polytope
\begin{equation}\label{eq:polytope}
 \mathcal P_j(s)=\left\{{\bm{\tau}}\in[0,1]^K:
       \sum_{h=1}^{K}\tau_h=1,\quad \tau_h\le A_{jh}(s)\tau_j\ (h\ne j)\right\}.
\end{equation}

For any ${\bm{\tau}}\in\mathcal P_j(s)$, put
\begin{equation}\label{eq:displacement}
 {\bm{m}}_j({\bm{\tau}})=\sum_{\substack{1\le h\le K\\h\ne j}}\tau_h{\bm{\delta}}_{jh},\qquad
 {\bm{V}}_j({\bm{\tau}})=\sum_{\substack{1\le h\le K\\h\ne j}}\tau_h{\bm{\delta}}_{jh}{\bm{\delta}}_{jh}^{\top}
                  -{\bm{m}}_j({\bm{\tau}}){\bm{m}}_j({\bm{\tau}})^\top.
\end{equation}

\noindent Upon setting ${\bm{\tau}}={\bm{\tau}}({\bm{y}})$ in \eqref{eq:displacement}, we obtain ${\bm{T}}({\bm{y}})-{\bm{v}}_j$ and ${\bm{V}}({\bm{y}})$, respectively. Note, however, that a vector in $\mathcal P_j(s)$ need not arise as the posterior probabilities at any point. For example, the vector with $\tau_j=1$ belongs to $\mathcal P_j(s)$, although no posterior probability can equal one. Since $\mathcal P_j(s)$ contains the vector of posterior probabilities for each point in the ball, a bound on ${\bm{V}}_j({\bm{\tau}})$ over $\mathcal P_j(s)$ holds for ${\bm{V}}({\bm{y}})$ throughout the ball.

\subsection{Directional control of the posterior covariance}

In order to make ${\bm{T}}$ a contraction on the closed ball of radius $0<r_j\le1$ about ${\bm{v}}_j$, we seek a bound of the form ${\bm{V}}({\bm{y}})\preceq\beta {\bm{I}}_p$, where $0<\beta<1$, for each ${\bm{y}}$ in the ball. The following proposition allows us to obtain such a bound by verifying finitely many matrix inequalities.

\begin{proposition}[Finite matrix bound]\label{prop:matrix}
For a fixed component $j$ and radius $r_j$, suppose there are a vector ${\bm{c}}_j\in\R^p$ and matrices ${\bm{\Lambda}}_{jh}\succeq{\bm{0}}$, $h\ne j$, such that
\begin{align}
 {\bm{c}}_j{\bm{c}}_j^\top+\sum_{\substack{1\le h\le K\\h\ne j}}A_{jh}(r_j){\bm{\Lambda}}_{jh}
      &\preceq\beta {\bm{I}}_p,\label{eq:matrix1}\\
 ({\bm{\delta}}_{jh}-{\bm{c}}_j)({\bm{\delta}}_{jh}-{\bm{c}}_j)^\top
      &\preceq\beta {\bm{I}}_p+{\bm{\Lambda}}_{jh},\qquad h\ne j.\label{eq:matrix2}
\end{align}
Then ${\bm{V}}_j({\bm{\tau}})\preceq\beta {\bm{I}}_p$ for every ${\bm{\tau}}\in\mathcal P_j(r_j)$.
\end{proposition}

To see how Proposition~\ref{prop:matrix} applies to \eqref{eq:modeiteration}, let ${\bm{y}}$ and ${\bm{y}}'$ be any two points in the closed ball of radius $r_j$ about ${\bm{v}}_j$. Since the ball is convex, the line segment joining these points lies in the ball. Integrating ${\bm{J}}_{{\bm{T}}}$ along this segment, we obtain, by \eqref{eq:derivatives} and the proposition,
\[
 \|{\bm{T}}({\bm{y}})-{\bm{T}}({\bm{y}}')\|\le\beta\|{\bm{y}}-{\bm{y}}'\|,
\]
and thus ${\bm{T}}$ has at most one fixed point in the ball. In order to establish the existence of such a point, we must now verify that ${\bm{T}}$ maps the ball into itself.

In the proof of Proposition~\ref{prop:matrix} (Appendix~\ref{app:geometry}), we bound the second moment about ${\bm{c}}_j$, with ${\bm{\Lambda}}_{jh}$ acting as a multiplier for the restriction $\tau_h\le A_{jh}(r_j)\tau_j$. For fixed mixture parameters and radii, we can verify the conditions of the proposition via semidefinite programming. For example, by taking the Schur complement, we can write \eqref{eq:matrix2} as
\[
 \begin{pmatrix}
  \beta {\bm{I}}_p+{\bm{\Lambda}}_{jh}&{\bm{\delta}}_{jh}-{\bm{c}}_j\\
  ({\bm{\delta}}_{jh}-{\bm{c}}_j)^\top&1
 \end{pmatrix}\succeq{\bm{0}}.
\]

Similarly, \eqref{eq:matrix1} can be expressed as a linear matrix inequality in ${\bm{c}}_j$ and the matrices ${\bm{\Lambda}}_{jh}$. Since the second moment about a fixed ${\bm{c}}_j$ is affine in the weights, we can bound it using $K(K-1)$ multiplier matrices in total, without enumerating the $2^{K-1}$ vertices of each polytope (cf. the matrix cube condition in \citealp[equation~(7)]{bental2002}).

\subsection{Local trace budgets}

\label{sec:budgets}
The upper bound $q$ on the trace in \eqref{eq:coarse} can be unnecessarily large. Consider, for instance, three means in the plane, two of which are close together and the third of which is far from both of the others. Near either of the first two means we would expect most of the variation in ${\bm{v}}_J$, conditionally on ${\bm{y}}$, to be in the direction joining the two means.

More precisely, let ${\bm{v}}_1=(0,0)^\top$, ${\bm{v}}_2=(d,0)^\top$ and ${\bm{v}}_3=(0,L)^\top$, with $0<d<L$. For fixed $d$, $s>0$ and mixing proportions,
\[ \sup_{\|{\bm{y}}-{\bm{v}}_1\|\le s} \tau_3({\bm{y}}) \le \sup_{\|{\bm{y}}-{\bm{v}}_1\|\le s}\frac{\tau_3({\bm{y}})}{\tau_1({\bm{y}})} \le \frac{\pi_3}{\pi_1}\exp(-L^2/2+sL)\longrightarrow0,\]
as $L\to\infty$, with a similar bound about ${\bm{v}}_2$ upon replacing $L$ by $\sqrt{L^2+d^2}$ and $\pi_1$ by $\pi_2$. We note that the conditional variance in the vertical direction is $L^2\tau_3({\bm{y}})\{1-\tau_3({\bm{y}})\}$ and thus tends to zero uniformly on both balls as the third mean recedes. At a mode, the variance in the horizontal direction is at most one, and hence the trace at a mode in either ball is at most one plus a quantity tending to zero, whereas the bound $q=2$ in \eqref{eq:coarse} is independent of $L$.

Let $\nu_j\ge1$ be a component-specific upper bound on $\tr {\bm{V}}({\bm{y}})$ at modes ${\bm{y}}$ for which ${\bm{v}}_j$ is a nearest mean. We refer to $\nu_j$ as the local trace budget of component $j$. To obtain such a bound, we choose a matrix ${\bm{0}}\preceq {\bm{M}}_j\preceq {\bm{I}}_p$ satisfying
\begin{equation}\label{eq:budget}
 \tr {\bm{M}}_j+\frac1\beta\sum_{\substack{1\le h\le K\\h\ne j}}A_{jh}(\sqrt q)
            {\bm{\delta}}_{jh}^\top({\bm{I}}_p-{\bm{M}}_j){\bm{\delta}}_{jh}\le\nu_j.
\end{equation}

\noindent To interpret \eqref{eq:budget}, suppose first that ${\bm{M}}_j$ is an orthogonal projection. At a mode ${\bm{y}}$ we have
\[ {\bm{u}}^\top {\bm{V}}({\bm{y}}){\bm{u}}\le {\bm{u}}^\top {\bm{u}}=1 \quad\text{for each }{\bm{u}}\in\operatorname{range}({\bm{M}}_j),\quad\|{\bm{u}}\|=1,\]
and thus the sum of the variances along an orthonormal basis of this subspace is at most $\tr {\bm{M}}_j$, since the rank of an orthogonal projection equals its trace. In the orthogonal complement, we bound the second moment about ${\bm{v}}_j$ via \eqref{eq:odds}. More precisely, for a nearest mean ${\bm{v}}_j$, we obtain
\[
 \tr\{({\bm{I}}_p-{\bm{M}}_j){\bm{V}}({\bm{y}})\}
 \le\sum_{\substack{1\le h\le K\\h\ne j}}
 A_{jh}(\sqrt q)\,{\bm{\delta}}_{jh}^{\top}({\bm{I}}_p-{\bm{M}}_j){\bm{\delta}}_{jh}.
\]
\noindent At this stage, \eqref{eq:coarse} only guarantees that a mode is within distance $\sqrt q$ of its nearest mean, so we evaluate the bounds on the posterior odds at $\sqrt q$.
To determine the smallest admissible value of $\nu_j$, we put
\[
 {\bm{W}}_j=\sum_{\substack{1\le h\le K\\h\ne j}}A_{jh}(\sqrt q){\bm{\delta}}_{jh}{\bm{\delta}}_{jh}^\top.
\]

Let $\lambda_\ell({\bm{W}}_j)$ and ${\bm{u}}_\ell$, $\ell\in[p]$, denote the eigenvalues and corresponding orthonormal eigenvectors of ${\bm{W}}_j$. In this eigenbasis, we can write the left-hand side of \eqref{eq:budget} as
\[
 \sum_{\ell=1}^p\left\{\frac{\lambda_\ell({\bm{W}}_j)}{\beta}
 +\left(1-\frac{\lambda_\ell({\bm{W}}_j)}{\beta}\right)m_\ell\right\},
 \qquad m_\ell={\bm{u}}_\ell^\top {\bm{M}}_j{\bm{u}}_\ell\in[0,1].
\]
\noindent If $\lambda_\ell({\bm{W}}_j)>\beta$, the $\ell$th summand is minimised by taking $m_\ell=1$. Otherwise, we can take $m_\ell=0$. We can make these choices simultaneously by taking ${\bm{M}}_j$ to be the orthogonal projection
\[
 {\bm{M}}_j^*=\sum_{\ell:\,\lambda_\ell({\bm{W}}_j)>\beta}{\bm{u}}_\ell{\bm{u}}_\ell^\top .
\]
\noindent Since $\nu_j\ge1$, the smallest admissible budget is
\begin{equation}\label{eq:spectralbudget}
 \nu_j^*=\max\left(1,\sum_{\ell=1}^p
                \min\bigl(1,\lambda_\ell({\bm{W}}_j)/\beta\bigr)\right)\le q,
\end{equation}

\noindent where the inequality follows since $\rank({\bm{W}}_j)\le q$ and $q\ge1$. Note that the value of $m_\ell$ is immaterial when $\lambda_\ell({\bm{W}}_j)=\beta$.

The factor $1/\beta$ in \eqref{eq:budget} arises from a second application of the same decomposition of the trace. At a mode ${\bm{y}}$ with nearest mean ${\bm{v}}_j$, the upper bound of one on each directional variance, together with the bounds on the posterior odds, implies $\tr {\bm{V}}({\bm{y}})\le\nu_j$. Then, for each ${\bm{\tau}}\in\mathcal P_j(r_j)$, Proposition~\ref{prop:matrix} bounds the corresponding directional variances by $\beta$. Since $r_j\le\sqrt q$, we can again use $A_{jh}(\sqrt q)$ to bound the weights $\tau_h$, $h\ne j$, and thus, upon multiplying \eqref{eq:budget} by $\beta$, we obtain $\tr {\bm{V}}_j({\bm{\tau}})\le\beta\nu_j$ for each ${\bm{\tau}}\in\mathcal P_j(r_j)$ (see Appendix~\ref{app:geometry}).

\subsection{One mode in each ball and no modes elsewhere}

We can now specify the separation required of the component means. Fix $\zeta>0$ and suppose that, for each ordered pair $j\ne h$,
\begin{equation}\label{eq:separation}
 d_{jh}^2\ge \nu_j+1+\zeta+r_j^2+\frac{\nu_j}{r_j^2}.
\end{equation}

\noindent Since $r_j$ and $\nu_j$ are specific to component $j$, the restriction obtained when we interchange $j$ and $h$ may differ from \eqref{eq:separation}. Accordingly, we require \eqref{eq:separation} for both orderings $(j,h)$ and $(h,j)$. Furthermore, since $0<r_j\le1$ and $\nu_j\ge1$, we have $r_j^2+\nu_j/r_j^2\ge1+\nu_j$, and thus $d_{jh}^2\ge2(1+\nu_j)+\zeta\ge4+\zeta$. The closed balls $\mathbb B_j=\{{\bm{y}}:\|{\bm{y}}-{\bm{v}}_j\|\le r_j\}$ are therefore disjoint, since each radius is at most one.

For $D^2>2(\nu+1)$ and $\nu\ge1$, define
\begin{equation}\label{eq:rho}
 \rho(D,\nu)^2=
 \frac{2\nu}{D^2-\nu-1+
          \sqrt{(D^2-\nu-1)^2-4\nu}}.
\end{equation}

\noindent That is, $\rho(D,\nu)^2$ is the smaller root of $w^2-(D^2-\nu-1)w+\nu=0$. We shall use this quadratic expression in the squared distance to bound the distance from a mode to its nearest mean.
\begin{theorem}[One mode per component]\label{thm:modes}
Suppose that \eqref{eq:matrix1}, \eqref{eq:matrix2}, \eqref{eq:budget}, and \eqref{eq:separation} hold for every $j\in[K]$ and $h\ne j$, with $0<\beta<1$, $\zeta>0$, $0<r_j\le1$, $\nu_j\ge1$, ${\bm{\Lambda}}_{jh}\succeq{\bm{0}}$, and ${\bm{0}}\preceq {\bm{M}}_j\preceq {\bm{I}}_p$. Then $f_{\bm{\theta}}$ has exactly $K$ modes. Furthermore, they are nondegenerate, and the $j$th mode lies in
\[
 \mathcal E_j=\{{\bm{x}}:\|{\bm{U}}({\bm{x}}-{\bm{\mu}}_j)\|<r_j\}.
\]
In the whitened coordinates, ${\bm{T}}$ maps $\mathbb B_j$ into its interior and is a contraction with constant at most $\beta$. Hence, from any starting point in $\mathbb B_j$, iteration \eqref{eq:modeiteration} converges to the unique mode of $\gamma$ in that ball. Finally, for every ${\bm{y}}\in\mathbb B_j$,
\begin{equation}\label{eq:invariance}
 \tau_j({\bm{y}})>\tfrac12,\qquad
 \|{\bm{T}}({\bm{y}})-{\bm{v}}_j\|
 \le\sqrt\beta\,\rho(D_j/\sqrt\beta,\nu_j)
 <\rho(D_j,\nu_j)<r_j.
\end{equation}
\end{theorem}

For fixed $\beta$ and $\zeta$, we refer to the radii $r_j$, trace budgets $\nu_j$, vectors ${\bm{c}}_j$, and matrices ${\bm{M}}_j$ and ${\bm{\Lambda}}_{jh}$, $j\in[K]$ and $h\ne j$, as a \emph{certificate} for the mixture if they satisfy the conditions of Theorem~\ref{thm:modes}.

We first consider how \eqref{eq:budget} and \eqref{eq:separation} rule out modes outside the balls. Let ${\bm{y}}$ be a mode, let ${\bm{v}}_j$ be a nearest mean and put $w=\|{\bm{y}}-{\bm{v}}_j\|^2$. By \eqref{eq:coarse} and the definition of the trace budget, $w\le\tr {\bm{V}}({\bm{y}})\le\nu_j$. To see how $w$ depends on the separation of the means, put $t=\tau_j({\bm{y}})$. At a mode, the posterior mean of ${\bm{v}}_J$ is ${\bm{y}}$. Thus, conditioning further on whether $J=j$, we obtain the two conditional means ${\bm{v}}_j$ and $({\bm{y}}-t{\bm{v}}_j)/(1-t)$. By the law of total covariance \citep[equation~(3)]{brillinger1969},
\[
 \frac{t}{1-t}({\bm{y}}-{\bm{v}}_j)({\bm{y}}-{\bm{v}}_j)^\top
 \preceq {\bm{V}}({\bm{y}})\preceq {\bm{I}}_p.
\]
\noindent Comparing the largest eigenvalues of the first and last matrices, we obtain $tw\le 1-t$, or equivalently $1-t\ge w/(1+w)$. On the other hand, the posterior second moment about ${\bm{v}}_j$ satisfies
\[
 \nu_j+w\ge\tr {\bm{V}}({\bm{y}})+w
 =\sum_{h\ne j}\tau_h({\bm{y}})d_{jh}^2
 \ge D_j^2(1-t)\ge\frac{D_j^2w}{1+w}.
\]
\noindent Upon multiplying by $1+w$ and rearranging, we then obtain
\[
 P_j(w)=w^2-(D_j^2-\nu_j-1)w+\nu_j\ge0.
\]
To determine which values of $w$ this inequality excludes, observe that, by \eqref{eq:separation},
\[
 \begin{aligned}
 P_j(r_j^2)&=r_j^2\bigl(\nu_j+1+r_j^2+\nu_j/r_j^2-D_j^2\bigr)
             \le -\zeta r_j^2<0,\\
 P_j(\nu_j)&=\nu_j\{2(\nu_j+1)-D_j^2\}<0,
 \end{aligned}
\]
\noindent where the last inequality follows from $r_j^2+\nu_j/r_j^2\ge\nu_j+1$ and $\zeta>0$. By the convexity of the quadratic expression, $P_j$ is negative throughout $[r_j^2,\nu_j]$, and since $P_j(w)\ge0$ and $w\le\nu_j$, we must have $w<r_j^2$.

In order to establish the existence of a mode in $\mathbb B_j$, we must now show that ${\bm{T}}({\bm{y}})\in\mathbb B_j$ whenever $\|{\bm{y}}-{\bm{v}}_j\|\le r_j$. Observe that such a point ${\bm{y}}$ need not be a mode. However, ${\bm{\tau}}({\bm{y}})\in\mathcal P_j(r_j)$, and $\tr{\bm{V}}_j({\bm{\tau}})\le\beta\nu_j$ for each ${\bm{\tau}}\in\mathcal P_j(r_j)$. Together with Proposition~\ref{prop:matrix} and \eqref{eq:separation}, this trace bound implies \eqref{eq:invariance}. Thus, ${\bm{T}}$ maps $\mathbb B_j$ into itself and, being a contraction, has a unique fixed point in $\mathbb B_j$. By \eqref{eq:derivatives}, the Hessian of $\log\gamma$ at this point is negative definite, and hence the fixed point is a mode, as detailed in Appendix~\ref{app:geometry}.

\section{How restrictive are the conditions?}\label{sec:examples}

For a fixed $\zeta>0$, the conditions of Theorem~\ref{thm:modes} are not necessary for one mode per component. For example, consider a mixture of two equally weighted univariate Gaussian densities with unit variance. In this case, the mixture is bimodal whenever the distance between the means exceeds two (see Appendix~\ref{app:relaxedmargins}). However, for each $0<r_j\le1$ and $\nu_j\ge1$, the right-hand side of \eqref{eq:separation} is at least $4+\zeta$. Thus, if the distance between the means is in $(2,\sqrt{4+\zeta})$, the mixture has one mode per component, although no choice of radii and trace budgets satisfies \eqref{eq:separation}.

We now consider whether we can simplify the conditions by using a common radius, by bounding the trace in place of the largest eigenvalue, or by using $q$ as the trace budget for each component. We examine each possibility in turn and defer the calculations to Appendix~\ref{app:comparisons}.

\subsection{Why the radii may need to differ}

Let $K=3$, $p=1$, $\sigma^2=1$ and
\[ (\mu_1,\mu_2,\mu_3)=(0,3,7),\qquad {\bm{\pi}}=\tfrac1{101}(50,50,1)^\top,\qquad (\beta,\zeta)=(0.9,0.01),\qquad \nu_j=1.\]
By \eqref{eq:separation}, the smallest common radius satisfying the separation condition is approximately $0.382251$. From Table~\ref{tab:radii}, we observe that, at this radius, the maximum variance over $\mathcal P_3(r)$ exceeds one. Furthermore, increasing the common radius enlarges the polytope and thus cannot decrease the maximum variance. Thus, no common radius satisfies both the separation and variance requirements.

\begin{figure}[!htb]
 \centering
 \includegraphics[width=.94\linewidth]{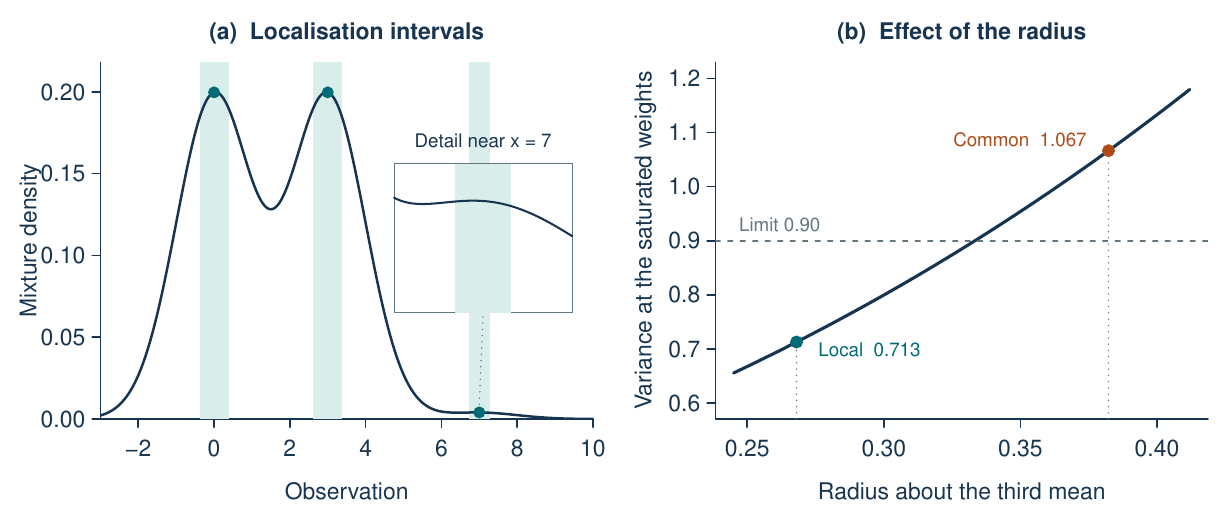}
 \caption{In (a) the dots give the density at the three means. The shaded intervals have radii $0.383$, $0.383$ and $0.269$. In (b) the variance is evaluated at the saturated weights. The dots mark the minimum local and common radii for the third component (Table~\ref{tab:radii}).}
 \label{fig:radii}
\end{figure}

For the third component, however, $D_3=4$, and thus we can reduce $r_3$ without changing either $r_1$ or $r_2$. In particular, taking $(r_1,r_2,r_3)=(0.383,0.383,0.269)$, we satisfy all the conditions of Theorem~\ref{thm:modes}. Figure~\ref{fig:radii} illustrates the effect of $r_3$ on the variance bound.

Here and throughout, we call the weights obtained by setting every ratio $\tau_h/\tau_j$, $h\ne j$, equal to its upper bound the \emph{saturated weights}. That is,
\[
 \tau_j^*=\left\{1+\sum_{h\ne j}A_{jh}(r_j)\right\}^{-1},\qquad
 \tau_h^*=A_{jh}(r_j)\tau_j^*,\quad h\ne j.
\]
\noindent Although this vector belongs to $\mathcal P_j(r_j)$, there need not exist a single point in the ball at which all the posterior odds attain their upper bounds.

\begin{table}[htbp]
\centering
\small\setstretch{1.1}
\caption{Maximum variance over the posterior-weight polytope $\mathcal P_j(r)$ for means $(0,3,7)$. For each component, \eqref{eq:separation} gives the minimum local radius. The largest of these is the minimum common radius.}
\label{tab:radii}
\begin{tabular}{cccc}
\toprule
Component & Local radius & Variance at local radius & Variance at common radius\\
\midrule
1 & 0.382251 & 0.293826 & 0.293826\\
2 & 0.382251 & 0.294320 & 0.294320\\
3 & 0.268046 & 0.712559 & 1.066673\\
\bottomrule
\end{tabular}
\end{table}

\subsection{A bound on the trace can be too restrictive}\label{sec:triangle}

Since $\tr {\bm{V}}_j({\bm{\tau}})$ is the sum of the nonnegative eigenvalues of ${\bm{V}}_j({\bm{\tau}})$, the conclusion of Proposition~\ref{prop:matrix} would also follow if we were to bound the trace by $\beta$ throughout $\mathcal P_j(r_j)$. To see why such a bound may be too restrictive, consider three equally weighted components with covariance ${\bm{I}}_2$ and means at the vertices of an equilateral triangle of side $2.8$ (cf. \citealp{carreira2003}).

\begin{figure}[!t]
 \centering
 \includegraphics[width=0.78\textwidth]{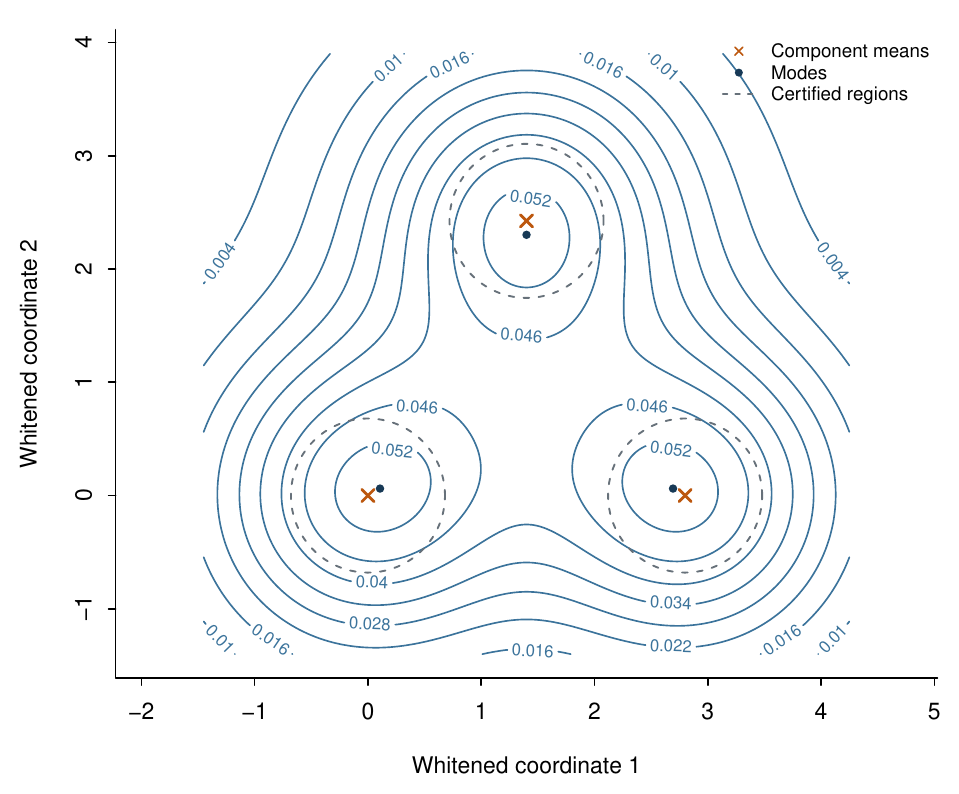}
 \caption{The mixture of Section~\ref{sec:triangle}. Crosses indicate the means, dashed circles delimit the balls of radius $0.68$ and filled circles indicate the modes. Starting at each mean, we required 25 iterations of \eqref{eq:modeiteration} for the distance between successive iterates to fall below $10^{-14}$ (Appendix~\ref{app:comparisons}).}
 \label{fig:triangle}
\end{figure}

Using the saturated weights at $r_j=0.68$, we obtain a covariance matrix with eigenvalues of approximately $0.976665$ and $0.412274$. We thus observe that both eigenvalues are less than one, although their sum exceeds one. In fact, with $\nu_j=2$ and $\zeta=0.01$, no admissible radius permits a uniform trace bound less than one. However, taking $\beta=0.99$ and $r_j=0.68$, we satisfy \eqref{eq:matrix1} and \eqref{eq:matrix2}, as well as the remaining conditions of Theorem~\ref{thm:modes} (Figure~\ref{fig:triangle}).

In this example, the squared distance between each pair of means is $2.8^2=7.84$. For comparison, the lower bound required in \citet[Theorem~4.8(b)]{bozorgnia2026}, applied to point masses smoothed by a standard Gaussian density, is at least $8(K-1)=16$ (see Appendix~\ref{app:comparisons}), which is substantially larger than $7.84$.

\subsection{The effect of a distant component}\label{sec:localbudgetexample}

We now return to the mixture of Section~\ref{sec:budgets}, with means $(0,0)$, $(2.3,0)$ and $(0,20)$, equal mixing proportions, and common covariance matrix ${\bm{I}}_2$. If we were to use $\nu_j=q=2$ and $\zeta=0.01$, then \eqref{eq:separation} would require $d_{12}^2\ge6.01$. However, $d_{12}^2=5.29<6.01$, and thus no choice of radii satisfies \eqref{eq:separation} with this common trace budget.

The third component contributes so little to the vertical variance near the first two means that we can take $\nu_j=1.001$ in \eqref{eq:budget} for each $j$. With this trace budget, $\beta=0.95$ and $(r_1,r_2,r_3)=(0.6,0.6,0.06)$, the mixture satisfies the conditions of Theorem~\ref{thm:modes}.

\section{Maximum likelihood estimation}\label{sec:fitting}

\subsection{The family of mixture densities}

We now consider the maximum likelihood estimation of the parameters of a mixture satisfying the conditions of Theorem~\ref{thm:modes}. A difficulty arises because the choice of the radii and trace budgets depends on the parameters that we wish to estimate. We need not, however, specify a unique certificate for each mixture. The existence of at least one such certificate suffices, and thus we can maximise the likelihood jointly over the mixture parameters and the certificate variables.

Throughout, we fix $K$, $p$, $\beta$ and $\zeta$ prior to observing the data. It will be convenient to parametrise the mixing proportions via $\pi_j=\exp(\alpha_j)/\sum_{h=1}^{K}\exp(\alpha_h)$, where $\alpha_K=0$. Write ${\bm{\alpha}}=(\alpha_1,\ldots,\alpha_K)^\top$ and let ${\bm{v}}=({\bm{v}}_1,\ldots,{\bm{v}}_K)$ be the $p\times K$ matrix of whitened means. Put ${\bm{\eta}}=({\bm{U}},{\bm{v}},{\bm{\alpha}})$. Under this parametrisation, the quadratic term in the logarithm of the $j$th Gaussian density is $-\|{\bm{U}}{\bm{x}}-{\bm{v}}_j\|^2/2$ (cf. the inverse factor parametrisation in \citealp[Section~5.2.1]{barratt2023}).

We restrict ${\bm{\eta}}$ to a fixed compact convex set $\mathcal E$ on which the diagonal entries of the upper triangular matrix ${\bm{U}}$ are bounded away from zero. Let $D_{\max}\ge\sqrt{4+\zeta}=D_0$ be an upper bound for the distances $\|{\bm{v}}_h-{\bm{v}}_j\|$ on $\mathcal E$.

For each $j$ and $h\ne j$, we replace $A_{jh}(r_j)$ in \eqref{eq:matrix1} by an auxiliary variable $a_{jh}\ge A_{jh}(r_j)$. Since ${\bm{\Lambda}}_{jh}\succeq{\bm{0}}$, the resulting inequality implies the original one. Conversely, we can always take $a_{jh}=A_{jh}(r_j)$.

Write
\[
 {\bm{z}}=({\bm{\eta}},{\bm{r}},{\bm{\nu}},{\bm{c}},{\bm{a}},{\bm{\Lambda}},{\bm{M}}),
\]

\noindent where ${\bm{r}}$, ${\bm{\nu}}$, ${\bm{c}}$, ${\bm{a}}$, ${\bm{\Lambda}}$ and ${\bm{M}}$ collect the quantities $r_j$, $\nu_j$, ${\bm{c}}_j$, $a_{jh}$, ${\bm{\Lambda}}_{jh}$ and ${\bm{M}}_j$, respectively. It follows from \eqref{eq:matrix1} and \eqref{eq:separation} that

\begin{equation}\label{eq:witnessbounds}
 r_j\ge D_{\max}^{-1},\qquad
 \nu_j\le\frac{D_{\max}^2-2-\zeta}{2},\qquad
 \|{\bm{c}}_j\|\le\sqrt\beta.
\end{equation}

\noindent Indeed, $\nu_j/r_j^2\le D_{\max}^2$ and $r_j^2+\nu_j/r_j^2\ge1+\nu_j$. Let $\mathcal C$ be a compact convex set of vectors ${\bm{z}}$ with ${\bm{\eta}}\in\mathcal E$, $D_{\max}^{-1}\le r_j\le1$, $\nu_j\ge1$, ${\bm{\Lambda}}_{jh}\succeq{\bm{0}}$ and ${\bm{0}}\preceq {\bm{M}}_j\preceq {\bm{I}}_p$. We can choose the upper bounds on $\nu_j$, $\|{\bm{c}}_j\|$, $a_{jh}$ and $\|{\bm{\Lambda}}_{jh}\|_F$ sufficiently large to include all feasible certificates on $\mathcal E$ (Appendix~\ref{app:compactness}).

Defining $\mathcal Z$ to be the set of feasible points in $\mathcal C$, we have ${\bm{z}}\in\mathcal Z$ if and only if ${\bm{z}}\in\mathcal C$ and, for every $j$ and $h\ne j$,
\begin{equation}\label{eq:exactlift}
\begin{aligned}
 A_{jh}(r_j)&\le a_{jh},\\
 {\bm{c}}_j{\bm{c}}_j^\top+\sum_{\substack{1\le h\le K\\h\ne j}}a_{jh}{\bm{\Lambda}}_{jh}&\preceq\beta {\bm{I}}_p,\\
 ({\bm{\delta}}_{jh}-{\bm{c}}_j)({\bm{\delta}}_{jh}-{\bm{c}}_j)^\top&\preceq\beta {\bm{I}}_p+{\bm{\Lambda}}_{jh},\\
 \tr {\bm{M}}_j+\beta^{-1}\sum_{\substack{1\le h\le K\\h\ne j}}A_{jh}(\sqrt q)
       {\bm{\delta}}_{jh}^\top({\bm{I}}_p-{\bm{M}}_j){\bm{\delta}}_{jh}&\le\nu_j,\\
 \nu_j+1+\zeta+r_j^2+\nu_j/r_j^2&\le d_{jh}^2.
\end{aligned}
\end{equation}

\noindent Assuming that $\mathcal Z$ is nonempty, we take as our parameter space the image of $\mathcal Z$ under the mapping ${\bm{\theta}}({\bm{z}})={\bm{\theta}}({\bm{\eta}})$, since the mixture density depends on ${\bm{z}}$ only via ${\bm{\eta}}$. That is,
\[
 \Theta=\{{\bm{\theta}}({\bm{z}}):{\bm{z}}\in\mathcal Z\},\qquad
 {\bm{\theta}}({\bm{\eta}})=\left({\bm{\pi}}({\bm{\alpha}}),{\bm{U}}^{-1}{\bm{v}},{\bm{U}}^{-1}{\bm{U}}^{-\top}\right).
\]

\subsection{Population and empirical minimisers}

Given observations ${\bm{X}}_1,\ldots,{\bm{X}}_n$, we define a maximum likelihood estimator of ${\bm{\theta}}$ to be any minimiser over $\Theta$ of
\begin{equation}\label{eq:empiricalrisk}
 R_n({\bm{\theta}})=-\frac1n\sum_{i=1}^n\log f_{\bm{\theta}}({\bm{X}}_i).
\end{equation}

\noindent In the sequel, we also write $R_n({\bm{z}})$ for $R_n({\bm{\theta}}({\bm{z}}))$. The set $\Theta$ is compact, since it is the continuous image of the compact set $\mathcal Z$. Since every point in $\Theta$ is the image of a point in $\mathcal Z$, minimisation over $\mathcal Z$ and minimisation over $\Theta$ are equivalent in the sense that they yield the same fitted mixtures.

Suppose that ${\bm{X}}_1,\ldots,{\bm{X}}_n$ are independent and identically distributed (IID) according to a probability measure $\mathbb{P}$ on $\R^p$, with $\mathbb{E}_{\mathbb{P}}\|{\bm{X}}\|^2<\infty$. Here and subsequently, ${\bm{X}}$ denotes a random variable with law $\mathbb{P}$. Put
\begin{equation}\label{eq:population}
 R({\bm{\theta}})=\mathbb{E}_{\mathbb{P}}\bigl(-\log f_{\bm{\theta}}({\bm{X}})\bigr),\qquad
 \mathcal A=\argmin_{{\bm{\theta}}\in\Theta}R({\bm{\theta}}),\qquad
 \mathcal A_n=\argmin_{{\bm{\theta}}\in\Theta}R_n({\bm{\theta}}),
\end{equation}

\noindent where $\mathcal A$ and $\mathcal A_n$ are the sets of population and empirical minimisers, respectively. We note that both sets are nonempty and compact (Appendix~\ref{app:statistics}). If $\mathbb{P}$ has density $p_0$ and $\KL(p_0\Vert f_{{\bm{\theta}}_*})<\infty$ for some ${\bm{\theta}}_*\in\Theta$, then the densities corresponding to the elements of $\mathcal A$ can be interpreted as the best approximations to $p_0$ in Kullback--Leibler divergence within the specified family (cf. \citealp{white1982}). In particular, if $p_0=f_{{\bm{\theta}}_0}$ for some ${\bm{\theta}}_0\in\Theta$, the target density is $f_{{\bm{\theta}}_0}$ and the parameters are identifiable up to a permutation of the components.

\section{Consistency of the fitted mixtures and their modes}\label{sec:statistics}

Suppose that two distinct densities maximise the expected log likelihood. At any given sample size, the likelihood may favour one of these densities over the other. For instance, in the two-component example of Appendix~\ref{app:exact}, the likelihood favours one of the two densities for each odd sample size. We thus wish to determine how far we must relax the requirement of exact maximisation in order to approximate all the population maximisers.

By the Weierstrass extreme value theorem, the continuous functions $\pi_j$, $\|{\bm{\mu}}_j\|$ and the smallest and largest eigenvalues of ${\bm{\Sigma}}$ attain their extrema on $\Theta$. Applying the resulting bounds in \eqref{eq:originalenvelope} to the Gaussian densities, we obtain finite constants $c_1$ and $c_2$ such that, for all ${\bm{\theta}}\in\Theta$ and ${\bm{x}}\in\R^p$,
\[
 |\log f_{\bm{\theta}}({\bm{x}})|\le c_1+c_2\|{\bm{x}}\|^2,
\]

\noindent where the right-hand side is integrable under the second moment assumption. Since $\log f_{{\bm{\theta}}}({\bm{x}})$ is continuous in ${\bm{\theta}}$ and $\Theta$ is compact, this integrable bound yields the uniform strong law (Appendix~\ref{app:statistics})
\begin{equation}\label{eq:ULLN}
 U_n=\sup_{{\bm{\theta}}\in\Theta}|R_n({\bm{\theta}})-R({\bm{\theta}})|
       \longrightarrow0\qquad\text{almost surely}.
\end{equation}

\subsection{Exact and approximate maximisers}

To compare two sets of parameters, we shall distinguish between the directed distance and the Hausdorff distance. For nonempty compact subsets $\mathcal D$ and $\mathcal H$ of $\Theta$, write
\[
 e(\mathcal D,\mathcal H)=\sup_{{\bm{\theta}}\in \mathcal D}\dist({\bm{\theta}},\mathcal H),\qquad
 d_H(\mathcal D,\mathcal H)=\max\bigl(e(\mathcal D,\mathcal H),e(\mathcal H,\mathcal D)\bigr).
\]

\noindent Observe that if $\mathcal D$ is a proper subset of $\mathcal H$, then $e(\mathcal D,\mathcal H)$ is zero, whereas the Hausdorff distance $d_H$ is positive. In our application, $\mathcal D$ will consist of the parameters whose average negative log likelihood is within $\varepsilon$ of the sample minimum. For $\varepsilon\ge0$, we define the sets of approximate empirical and population minimisers, respectively, by
\[
 \mathcal A_n(\varepsilon)=\{{\bm{\theta}}\in\Theta:
        R_n({\bm{\theta}})\le\min_\Theta R_n+\varepsilon\},\qquad
 \mathcal A(\varepsilon)=\{{\bm{\theta}}\in\Theta:
        R({\bm{\theta}})\le\min_\Theta R+\varepsilon\}.
\]

\noindent Put $\mathcal A(\varepsilon)=\varnothing$ for $\varepsilon<0$ and, for $\varepsilon\ge0$, define $\omega(\varepsilon)=\sup_{{\bm{\theta}}\in\mathcal A(\varepsilon)}\dist({\bm{\theta}},\mathcal A)$. This quantity is the directed distance from the approximate to the exact population minimisers. By the continuity of the population risk and the compactness of $\Theta$, $\omega(\varepsilon)\to0$ as $\varepsilon\downarrow0$.

In order to obtain the following result, we use the bound $U_n$ twice, firstly to compare $R_n$ with $R$ at a candidate minimiser and secondly to bound the difference between their minima (cf. \citealp{newey1994,rockafellar1998}). For a related result regarding the convergence in probability of sets of approximate maximisers, see \citet[Theorem~1]{blevins2015}.
\begin{theorem}[Consistency of likelihood solution sets]\label{thm:sets}
Under the assumptions of Section~\ref{sec:fitting}, for each $\varepsilon\ge0$,
\[
 \left|\min_\Theta R_n-\min_\Theta R\right|\le U_n,\qquad
 \mathcal A(\varepsilon-2U_n)\subseteq\mathcal A_n(\varepsilon)\subseteq\mathcal A(\varepsilon+2U_n).
\]
For any measurable sequence $\varepsilon_n\ge0$, we have, almost surely,
\begin{align}
 \varepsilon_n\to0\quad &\Longrightarrow\quad
 e(\mathcal A_n(\varepsilon_n),\mathcal A)\le\omega(\varepsilon_n+2U_n)\to0,\label{eq:outer}\\
 \varepsilon_n>0,\quad \varepsilon_n\to0,\quad U_n/\varepsilon_n\to0\quad &\Longrightarrow\quad
 d_H(\mathcal A_n(\varepsilon_n),\mathcal A)\to0.\label{eq:hausdorff}
\end{align}
If $\mathcal A$ consists of one point (up to permutations), the exact empirical minimiser sets converge almost surely in Hausdorff distance when the parameter distance is minimised over permutations of the component labels.
\end{theorem}

Taking $\varepsilon_n=0$ in \eqref{eq:outer}, we obtain the strong consistency of any sequence of maximum likelihood estimators relative to $\mathcal A$. This one-sided convergence does not, in general, imply that we can approximate each population minimiser by an exact empirical minimiser. However, whenever $\varepsilon_n\ge2U_n$,
\[
 \mathcal A=\mathcal A(0)\subseteq\mathcal A(\varepsilon_n-2U_n)
 \subseteq\mathcal A_n(\varepsilon_n).
\]
\noindent That is, every population minimiser is itself an approximate empirical minimiser, and thus the directed distance from the population minimisers to the approximate empirical minimisers is zero.

\subsection{Consistency of the densities and modes}

Write $\mathcal M({\bm{\theta}})$ for the unordered set of modes of $f_{{\bm{\theta}}}$. At each ${\bm{x}}\in\mathcal M({\bm{\theta}})$, the chain rule, \eqref{eq:derivatives} and Proposition~\ref{prop:matrix} give the Hessian bound
\begin{equation}\label{eq:curvature}
 \nabla_{{\bm{x}}}^2\log f_{{\bm{\theta}}}({\bm{x}})={\bm{U}}^\top\{\nabla^2\log\gamma({\bm{U}}{\bm{x}})\}{\bm{U}}
 \preceq-(1-\beta){\bm{\Sigma}}^{-1}.
\end{equation}

By the compactness of $\Theta$, the largest eigenvalue of ${\bm{\Sigma}}$ is bounded uniformly from above. It follows from \eqref{eq:curvature} that the Hessian is uniformly nonsingular, and thus we can apply the implicit function theorem to the stationarity equation in a neighbourhood of each mode. Since each density has exactly $K$ modes, the $K$ local solutions account for all of the modes. Hence $\mathcal M({\bm{\theta}})$ varies continuously with the parameters in the Hausdorff metric. Observe that the mapping ${\bm{\theta}}\mapsto f_{{\bm{\theta}}}$ is also continuous in $\mathcal L^1(\R^p)$ (Appendix~\ref{app:statistics}).

The mappings ${\bm{\theta}}\mapsto f_{{\bm{\theta}}}$ and ${\bm{\theta}}\mapsto\mathcal M({\bm{\theta}})$ are uniformly continuous on the compact parameter space. Thus, for the corresponding collections of densities and of sets of modes, we also have almost sure convergence in directed distance under the conditions of \eqref{eq:outer} and in Hausdorff distance under those of \eqref{eq:hausdorff}. For the modes, each element of $\{\mathcal M({\bm{\theta}}):{\bm{\theta}}\in\mathcal A\}$ is itself a set of $K$ points. To compare this collection of mode sets with $\{\mathcal M({\bm{\theta}}):{\bm{\theta}}\in\mathcal A_n(\varepsilon_n)\}$, we use the Hausdorff distance between two such sets of points.

In particular, when the sampling density belongs to the fitted family, the set of modes of any maximum likelihood estimate converges almost surely in Hausdorff distance to the set of modes of the sampling density. To see why we keep the margins $1-\beta$ and $\zeta$ fixed, consider the example of Appendix~\ref{app:relaxedmargins}, in which two modes coalesce as the margins vanish.

\subsection{Choice of the likelihood tolerance}

Since $U_n$ depends on the unknown sampling distribution, the inequality $\varepsilon_n\ge2U_n$ offers little direct guidance in choosing a tolerance. However, under the additional assumption of a finite fourth moment, we can specify a sequence of tolerances for which this inequality holds eventually, almost surely.

\begin{corollary}[An explicit tolerance]\label{cor:tolerance}
If $\mathbb{E}_{\mathbb{P}}\|{\bm{X}}\|^4<\infty$, then
\[
 U_n=O_{\mathbb{P}}(n^{-1/2}),\qquad
 U_n=o_{\mathrm{a.s.}}\bigl(\log(en)/\sqrt n\bigr).
\]
In particular, $\varepsilon_n=\log(en)/\sqrt n$ gives \eqref{eq:hausdorff} on the scale of the average negative log likelihood $R_n({\bm{\theta}})$ in \eqref{eq:empiricalrisk}.
\end{corollary}

The proof is given in Appendix~\ref{app:statistics}. We can verify that a computed estimate meets the prescribed tolerance by finding a lower bound on the global minimum of the empirical risk that is within $\varepsilon_n$ of the empirical risk at the estimate.

\section{Fitting a mixture with one mode per component}\label{sec:algorithm}

Suppose that we have obtained a mixture with one mode per component. If we now increase the likelihood, we may lose a mode or introduce a new one. In order to avoid either possibility, we restrict the optimisation at each iteration to a convex subset of $\mathcal Z$ on which the modal restrictions are satisfied.

\subsection{Obtaining a starting value}\label{sec:initialisation}

Given a proposed value of ${\bm{\eta}}\in\mathcal E$, we wish to determine whether the corresponding mixture admits a certificate. Increasing the radii makes it easier to satisfy \eqref{eq:separation} but increases the upper bounds on the posterior odds in \eqref{eq:matrix1}. The larger coefficients make it more difficult to satisfy \eqref{eq:matrix1}. We can, however, avoid a search over the radii by taking the smallest radii permitted by \eqref{eq:separation}.

To this end, take the minimum budgets $\nu_j^*$ of \eqref{eq:spectralbudget} and the projections ${\bm{M}}_j^*$ obtained by retaining the eigenvectors of ${\bm{W}}_j$ with eigenvalues greater than $\beta$ (Section~\ref{sec:budgets}). Upon writing $B_j=D_j^2-\zeta-\nu_j^*-1$, we can express the separation conditions for component $j$ as $r_j^2+\nu_j^*/r_j^2\le B_j$. The left-hand side decreases to $1+\nu_j^*$ as $r_j$ increases to one, and thus no admissible radius exists if $B_j<1+\nu_j^*$. Otherwise, solving the quadratic inequality in $r_j^2$, we obtain the minimum radius from
\[
 r_j^2=\frac{2\nu_j^*}{B_j+\sqrt{B_j^2-4\nu_j^*}}.
\]

To see that we can make these choices without loss of generality, suppose that we are given a certificate. We can first reduce the budgets to $\nu_j^*$ by setting ${\bm{M}}_j={\bm{M}}_j^*$, which relaxes the separation conditions, since the lower bound on $d_{jh}^2$ in \eqref{eq:separation} is increasing in $\nu_j$ for fixed $r_j$. We can then reduce the radii to the minimum values just obtained, thereby decreasing the coefficients of the positive semidefinite multipliers in \eqref{eq:matrix1}, without affecting \eqref{eq:matrix2}.

Taking $a_{jh}=A_{jh}(r_j)$, we need only solve a semidefinite feasibility problem in ${\bm{c}}$ and ${\bm{\Lambda}}$. If the problem is feasible and the resulting vector belongs to $\mathcal C$, the certificate, together with the proposed ${\bm{\eta}}$, gives a starting value ${\bm{z}}_0\in\mathcal Z$ for the MM algorithm. Alternatively, we may use the construction of Appendix~\ref{app:scalar} when its conditions hold, or take one of the mixtures of Section~\ref{sec:examples} and its certificate, provided that they satisfy the prescribed bounds and margins.

\subsection{Majorisation of the negative log likelihood}

In the absence of the modal restrictions, a natural approach to fitting the mixture is to use the expectation--maximisation (EM) algorithm of \citet{dempster1977}. With the restrictions in place, however, the difficulty lies in the maximisation step. Although the EM auxiliary function is concave in our parametrisation, the set defined by \eqref{eq:exactlift} need not be convex. We therefore construct a majorisation--minimisation (MM) algorithm (see, e.g., \citealp{lange2016,nguyen2017}) by combining the auxiliary function with a convex inner approximation of $\mathcal Z$ (cf. \citealp{scutari2016}).

At iteration $t$, let ${\bm{z}}_t\in\mathcal Z$ be the current iterate. Using this iterate, we compute the posterior probability $R_{ij}^t$ that observation ${\bm{X}}_i$ belongs to component $j$ and write $N_j^t=\sum_{i=1}^n R_{ij}^t$. Here, we use ${\bm{u}}$ to denote a trial value of ${\bm{z}}$, with corresponding entries ${\bm{U}}_{{\bm{u}}}$, ${\bm{v}}_{{\bm{u}},j}$, etc. Up to an additive constant independent of ${\bm{u}}$, the conditional expectation of the complete-data log likelihood given the observations is
\begin{equation}\label{eq:Q}
\begin{aligned}
 Q_n({\bm{u}}\mid {\bm{z}}_t)
 ={}&n\sum_{b=1}^p\log {\bm{U}}_{{\bm{u}},bb}
 -\frac12\sum_{i=1}^n\sum_{j=1}^KR_{ij}^t\|{\bm{U}}_{\bm{u}}{\bm{X}}_i-{\bm{v}}_{{\bm{u}},j}\|^2\\
 &+\sum_{j=1}^{K}N_j^t\alpha_{{\bm{u}},j}
       -n\log\sum_{h=1}^{K}\exp(\alpha_{{\bm{u}},h}).
\end{aligned}
\end{equation}

The terms involving the mixing proportions are concave in ${\bm{\alpha}}_{{\bm{u}}}$ since the logarithm of a sum of exponentials is convex. The remaining terms are positive multiples of logarithms of diagonal entries and negative multiples of squared norms of affine functions, and thus $Q_n$ is concave in ${\bm{u}}$. Furthermore, $Q_n$ is constant in the certificate coordinates.

For $\chi>0$, put
\begin{equation}\label{eq:H}
 H_n({\bm{u}}\mid {\bm{z}}_t)=R_n({\bm{z}}_t)
 -\frac{Q_n({\bm{u}}\mid {\bm{z}}_t)-Q_n({\bm{z}}_t\mid {\bm{z}}_t)}n
 +\frac\chi2\|{\bm{u}}-{\bm{z}}_t\|^2,
\end{equation}
where the last term is a \emph{proximal penalty} on the distance between the proposed and current iterates. Since the squared norm is the sum of the squared changes in all coordinates, including those of the certificate, $H_n(\cdot\mid {\bm{z}}_t)$ is strongly convex in all the coordinates.

To verify the majorisation, denote the vector of posterior probabilities for ${\bm{X}}_i$ at ${\bm{u}}$ by ${\bm{R}}_i^{{\bm{u}}}$. Observe that the joint density of an observation and its label is the product of the marginal density of the observation and the posterior probability of the label. Taking logarithms of this factorisation and averaging with respect to the conditional distribution of the labels at ${\bm{z}}_t$, we obtain
\[
 H_n({\bm{u}}\mid {\bm{z}}_t)-\frac{\chi}{2}\|{\bm{u}}-{\bm{z}}_t\|^2-R_n({\bm{u}})
 =\frac1n\sum_{i=1}^n\KL({\bm{R}}_i^t\Vert {\bm{R}}_i^{\bm{u}}),
\]
where $\KL$ denotes the Kullback--Leibler divergence. Since each divergence is nonnegative and vanishes at ${\bm{u}}={\bm{z}}_t$, its derivative with respect to ${\bm{u}}$ also vanishes there. Hence $H_n(\cdot\mid {\bm{z}}_t)$ agrees with $R_n$ to first order at ${\bm{z}}_t$, and
\begin{equation}\label{eq:EMbound}
 R_n({\bm{u}})\le H_n({\bm{u}}\mid {\bm{z}}_t)-\frac\chi2\|{\bm{u}}-{\bm{z}}_t\|^2.
\end{equation}

\subsection{A convex subset of the feasible set}

We now give the restrictions used in place of \eqref{eq:exactlift} at iteration $t$. Each of these new restrictions implies the corresponding original restriction and is satisfied at ${\bm{z}}_t$. Note that an inequality that holds identically on $\mathcal C$ requires no approximation. For example, if we fix ${\bm{M}}_j={\bm{I}}_p$ and $\nu_j=p$, the trace restriction reduces to $p\le p$ for every choice of the remaining variables. In this case, we omit the trace restriction from the convex subproblem, since approximating it could needlessly restrict the feasible set of the subproblem.

For a fixed ordered pair $(j,h)$, $j\ne h$, write
\[
 \begin{gathered}
 {\bm{\delta}}={\bm{\delta}}_{jh},\quad d=\|{\bm{\delta}}\|,\quad
 r=r_j,\quad \nu=\nu_j,\quad a=a_{jh},\quad
 {\bm{\Lambda}}={\bm{\Lambda}}_{jh},\quad {\bm{M}}={\bm{M}}_j,\\
 \Delta\alpha=\alpha_h-\alpha_j,\qquad
 {\bm{\xi}}=({\bm{\delta}},\Delta\alpha,{\bm{M}}).
 \end{gathered}
\]
\noindent Thus, $\|{\bm{\xi}}\|^2=\|{\bm{\delta}}\|^2+(\Delta\alpha)^2+\|{\bm{M}}\|_F^2$. We shall use the subscript $t$ to denote evaluation at ${\bm{z}}_t$ and write $t$ as a superscript when the component indices are present (e.g., $\nu_t=\nu_j^t$ and ${\bm{\xi}}_t={\bm{\xi}}_{jh}^t$). Put ${\bm{e}}_t={\bm{\delta}}_t/d_t$ and $b_t=d_t-r_t$. Appendix~\ref{app:algorithm} verifies that the bounds agree with the original expressions in value and first derivative at ${\bm{z}}_t$.

\paragraph{Posterior odds.}

To bound the posterior odds from above, it suffices to bound $d^2/2-rd$ from below. Since $d_t\ge D_0>2$ and $r_t\le1$, $b_t$ is positive. We can thus use the concave lower bound
\[
 L_t({\bm{\delta}},r)=b_t({\bm{e}}_t^\top{\bm{\delta}}-r)-b_t^2/2-r^2/2
 \le \|{\bm{\delta}}\|^2/2-r\|{\bm{\delta}}\|.
\]

\noindent The two sides agree in value and have equal gradients at $({\bm{\delta}}_t,r_t)$. Upon substituting the negative of this lower bound in the exponent and recalling that $\pi_h/\pi_j=\exp(\alpha_h-\alpha_j)$, we require
\begin{equation}\label{eq:innerodds}
 a_{jh}\ge\exp\bigl(\alpha_h-\alpha_j-L_t({\bm{\delta}}_{jh},r_j)\bigr).
\end{equation}

\paragraph{Separation and radii.}

To obtain an upper bound on $\nu/r^2$, we apply Young's inequality $xy\le(x^2+y^2)/2$ with $x=\nu/(\sqrt{\nu_t}\,r_t)$ and $y=\sqrt{\nu_t}\,r_t/r^2$. To bound $d^2$ in \eqref{eq:separation} from below, we use
\[
 d^2=2{\bm{\delta}}_t^\top {\bm{\delta}}-d_t^2+\|{\bm{\delta}}-{\bm{\delta}}_t\|^2
 \ge 2{\bm{\delta}}_t^\top {\bm{\delta}}-d_t^2.
\]
\noindent The errors in the two bounds are $(x-y)^2/2$ and $\|{\bm{\delta}}-{\bm{\delta}}_t\|^2$, respectively. Both errors and their gradients vanish at the current iterate, and the resulting restriction is
\begin{equation}\label{eq:innersep}
 1+\zeta+\nu_j+r_j^2+
 \frac{\nu_j^2}{2\nu_j^t(r_j^t)^2}
 +\frac{\nu_j^t(r_j^t)^2}{2r_j^4}
 \le2({\bm{\delta}}_{jh}^t)^\top{\bm{\delta}}_{jh}-(d_{jh}^t)^2.
\end{equation}

\paragraph{Matrix products.}

Following \citet{tran2012}, we write the bilinear term $a{\bm{\Lambda}}$ as a difference of matrix squares and linearise the concave part. For any fixed $\kappa>0$, we thus obtain the upper bound
\begin{equation}\label{eq:matrixmajorant}
\begin{aligned}
 \mathcal U_t(a,{\bm{\Lambda}})
 ={}&a_t{\bm{\Lambda}}+a{\bm{\Lambda}}_t-a_t{\bm{\Lambda}}_t\\
 &+\frac14\left\{\sqrt\kappa(a-a_t){\bm{I}}_p+
                 \frac{{\bm{\Lambda}}-{\bm{\Lambda}}_t}{\sqrt\kappa}\right\}^2.
\end{aligned}
\end{equation}

\noindent Indeed, $\mathcal U_t(a,{\bm{\Lambda}})-a{\bm{\Lambda}}$ is positive semidefinite and the upper bound agrees with the product in value and first derivative at $(a_t,{\bm{\Lambda}}_t)$ (Appendix~\ref{app:algorithm}). We refer to this point as the \emph{expansion point}. Writing $\mathcal U_{jh}^t$ for the bound in \eqref{eq:matrixmajorant} with expansion point $(a_{jh}^t,{\bm{\Lambda}}_{jh}^t)$, we impose
\begin{align}
 {\bm{c}}_j{\bm{c}}_j^\top+\sum_{h\ne j}\mathcal U_{jh}^t(a_{jh},{\bm{\Lambda}}_{jh})
 &\preceq\beta {\bm{I}}_p,\label{eq:innermat1}\\
 ({\bm{\delta}}_{jh}-{\bm{c}}_j)({\bm{\delta}}_{jh}-{\bm{c}}_j)^\top
 &\preceq \beta {\bm{I}}_p+{\bm{\Lambda}}_{jh},\quad h\ne j.\label{eq:innermat2}
\end{align}
\noindent We note that the restriction \eqref{eq:innermat2} is unchanged from the third inequality in \eqref{eq:exactlift}, since the outer product of an affine vector with itself is convex in the L\"owner ordering.
\paragraph{Local trace budgets.}

When the trace budget constraint does not hold identically on $\mathcal C$, we impose the additional restriction
\begin{equation}\label{eq:trust}
 \|{\bm{\delta}}_{jh}-{\bm{\delta}}_{jh}^t\|\le\varrho,\qquad 0<\varrho<D_0/2,
\end{equation}
where $\varrho$ is fixed. This restriction keeps the distance between the two whitened means bounded away from zero and permits us to bound the second derivatives of the summand
\begin{equation}\label{eq:h}
 \varphi({\bm{\xi}})=\exp\bigl(\Delta\alpha-\|{\bm{\delta}}\|^2/2+\sqrt q\|{\bm{\delta}}\|\bigr)
               {\bm{\delta}}^\top({\bm{I}}_p-{\bm{M}}){\bm{\delta}}.
\end{equation}

If we use the local curvature bound of Appendix~\ref{app:algorithm}, we also restrict the change in the log odds of the mixing proportions by requiring
\begin{equation}\label{eq:logtrust}
 |\Delta\alpha-(\Delta\alpha)_t|\le\varrho_{{\bm{\alpha}}}
\end{equation}
for a fixed $\varrho_{{\bm{\alpha}}}>0$. For each trial point in $\mathcal C$ satisfying the applicable restrictions, every vector on the segment from ${\bm{\delta}}_t$ to ${\bm{\delta}}$ has norm at least $D_0-\varrho>0$. Thus, $\varphi$ is twice continuously differentiable along the corresponding segment from ${\bm{\xi}}_t$ to ${\bm{\xi}}$. Choose $L_\varphi>0$ such that, for every such trial point,
\[
 \left\|\nabla^2\varphi\bigl({\bm{\xi}}_t+s({\bm{\xi}}-{\bm{\xi}}_t)\bigr)\right\|_{\rm op}
 \le L_\varphi,\qquad 0\le s\le1,
\]
where, for ${\bm{h}}=({\bm{d}},b,{\bm{N}})$, we put $\|{\bm{h}}\|^2=\|{\bm{d}}\|^2+b^2+\|{\bm{N}}\|_F^2$ and
\[
 \|\nabla^2\varphi({\bm{\xi}})\|_{\rm op}
 =\sup_{\|{\bm{h}}\|=\|{\bm{k}}\|=1}
 \bigl|\nabla^2\varphi({\bm{\xi}})[{\bm{h}},{\bm{k}}]\bigr|.
\]
\noindent We can use a common bound on the Hessian norm or one that varies continuously with ${\bm{z}}_t$ (Appendix~\ref{app:algorithm}).

Applying Taylor's theorem along this segment, we find that $\varphi({\bm{\xi}})$ is bounded above by
\begin{equation}\label{eq:hhat}
 \widehat{\varphi}({\bm{\xi}}\mid{\bm{\xi}}_t)
 =\varphi({\bm{\xi}}_t)+\ip{\nabla \varphi({\bm{\xi}}_t)}{{\bm{\xi}}-{\bm{\xi}}_t}
             +\frac{L_{\varphi}}{2}\|{\bm{\xi}}-{\bm{\xi}}_t\|^2,
\end{equation}
and hence it suffices to impose
\begin{equation}\label{eq:innerbudget}
 \tr {\bm{M}}_j+\beta^{-1}\sum_{\substack{1\le h\le K\\h\ne j}}
       \widehat{\varphi}({\bm{\xi}}_{jh}\mid{\bm{\xi}}_{jh}^t)\le\nu_j.
\end{equation}

\noindent When we estimate ${\bm{M}}$, the summand $\varphi$ may vanish at ${\bm{\xi}}_t$ although its derivative with respect to ${\bm{M}}$ does not. In particular,
\[
 \nabla_{{\bm{M}}}\varphi({\bm{\xi}}_t)
 =-\exp\bigl((\Delta\alpha)_t-d_t^2/2+\sqrt q\,d_t\bigr)
       {\bm{\delta}}_t {\bm{\delta}}_t^\top\ne {\bm{0}} .
\]
\noindent Thus, in order that the first derivatives of $\varphi$ and its upper bound agree at ${\bm{\xi}}_t$, we include ${\bm{M}}$ along with ${\bm{\delta}}$ and $\Delta\alpha$ as components of ${\bm{\xi}}$ in \eqref{eq:hhat}.

Omitting the approximations to inequalities that hold identically on $\mathcal C$, let $\mathcal K({\bm{z}}_t)$ denote the subset of $\mathcal C$ for which \eqref{eq:innerodds}, \eqref{eq:innersep}, \eqref{eq:innermat1} and \eqref{eq:innermat2} hold for each ordered pair. Whenever we impose the trace restriction, we further require that \eqref{eq:trust} and \eqref{eq:innerbudget} hold. For the local curvature bound, we also impose \eqref{eq:logtrust}. By construction,
\[
 {\bm{z}}_t\in\mathcal K({\bm{z}}_t)\subseteq\mathcal Z.
\]

\noindent Furthermore, the set $\mathcal K({\bm{z}}_t)$ is convex and thus we may move any fraction of the way from ${\bm{z}}_t$ to the minimiser of $H_n(\cdot\mid {\bm{z}}_t)$ over $\mathcal K({\bm{z}}_t)$ without violating the modal restrictions. More precisely, we may take
\begin{equation}\label{eq:update}
 {\bm{u}}_t=\argmin_{{\bm{u}}\in\mathcal K({\bm{z}}_t)}H_n({\bm{u}}\mid {\bm{z}}_t),\qquad
 {\bm{z}}_{t+1}={\bm{z}}_t+\lambda_t({\bm{u}}_t-{\bm{z}}_t),
 \quad 0<\lambda_{\min}\le\lambda_t\le1,
\end{equation}
where the minimiser ${\bm{u}}_t$ is unique by strong convexity. Since $H_n({\bm{u}}_t\mid {\bm{z}}_t)\le H_n({\bm{z}}_t\mid {\bm{z}}_t)=R_n({\bm{z}}_t)$, it follows from convexity and \eqref{eq:EMbound} that $R_n({\bm{z}}_{t+1})\le R_n({\bm{z}}_t)$.

\subsection{Convergence of the fitting iteration}

We have so far established that the likelihood is nondecreasing. In order to show that each accumulation point of the sequence of iterates is stationary, we require the following constraint qualification. Writing each inequality with zero on the right-hand side, we seek a direction along which the directional derivatives of all the active scalar constraints are strictly negative. For each active matrix constraint, the derivative in the same direction must be negative definite on the null space of the constraint matrix.

We retain the restriction ${\bm{z}}\in\mathcal C$ separately. Thus, for instance, the bounds on $r_j$ and $\nu_j$, the positive semidefiniteness of ${\bm{\Lambda}}_{jh}$ and the bounds ${\bm{0}}\preceq{\bm{M}}_j\preceq{\bm{I}}_p$ are included in $\mathcal C$. Of the inequalities in \eqref{eq:exactlift}, we omit those that hold identically on $\mathcal C$, such as the trace restriction when ${\bm{M}}_j={\bm{I}}_p$ and $\nu_j=p$ are fixed. We denote the remaining scalar and matrix inequalities in \eqref{eq:exactlift} generically by $g_i({\bm{z}})\le0$, $i\in\mathcal I$, and ${\bm{G}}_k({\bm{z}})\preceq{\bm{0}}$, $k\in\mathcal J$, respectively. We say that a scalar inequality is active at ${\bm{z}}$ if $g_i({\bm{z}})=0$ and that a matrix inequality is active at ${\bm{z}}$ if ${\bm{G}}_k({\bm{z}})$ is singular. For each active matrix inequality, let the columns of ${\bm{E}}_k$ form an orthonormal basis of $\ker {\bm{G}}_k({\bm{z}})$. For a scalar- or matrix-valued function $G$, write
\[ \partial_{\bm{d}} G({\bm{z}})=\left.\frac{\mathrm d}{\mathrm{d}s}G({\bm{z}}+s{\bm{d}})\right|_{s=0}\]
for the directional derivative of $G$ at ${\bm{z}}$ in the direction ${\bm{d}}$. In particular, $\partial_{\bm{d}}{\bm{G}}_k({\bm{z}})$ has the same dimensions as ${\bm{G}}_k({\bm{z}})$. Our constraint qualification is that there exists a direction ${\bm{d}}$ such that ${\bm{z}}+s{\bm{d}}\in\mathcal C$ for all sufficiently small $s>0$ and
\begin{equation}\label{eq:CQ}
 \partial_{\bm{d}} g_i({\bm{z}})<0 \quad (\text{when } i \text{ is active}),\qquad
 {\bm{E}}_k^\top\partial_{\bm{d}} {\bm{G}}_k({\bm{z}}){\bm{E}}_k\prec{\bm{0}}\quad(\text{when } k \text{ is active}).
\end{equation}

We say that ${\bm{z}}\in\mathcal Z$ is a stationary point if it satisfies the Karush--Kuhn--Tucker (KKT) conditions for the minimisation of $R_n$ over $\mathcal Z$ and denote the set of such points by $\mathcal S_n$. Here, the KKT conditions apply to all the coordinates of ${\bm{z}}$, including those of the certificate (cf. Appendix~\ref{app:projection}).
\begin{theorem}[Convergence to the stationary set]\label{thm:MM}
For a fixed sample, let $\{{\bm{z}}_t\}$ be generated by \eqref{eq:update} from ${\bm{z}}_0\in\mathcal Z$, with fixed $\chi,\kappa>0$ and with the curvature bounds, trust regions and step fractions specified above. Suppose that \eqref{eq:CQ} is satisfied at each accumulation point of $\{{\bm{z}}_t\}$. Then $\{R_n({\bm{z}}_t)\}$ is nonincreasing and converges to a finite limit, with
\[
 \dist({\bm{z}}_t,\mathcal S_n)\longrightarrow0.
\]
The set of accumulation points is a nonempty compact connected subset of $\mathcal S_n$ on which $R_n$ is constant. If the stationary points at the attained value are isolated, ${\bm{z}}_t$ converges to a single point. Lastly, every iterate, as well as every accumulation point of the sequence, represents a mixture with exactly $K$ nondegenerate modes.
\end{theorem}

In Appendix~\ref{app:algorithm}, we use \eqref{eq:CQ} to establish the continuity of the minimiser of the convex subproblem at each accumulation point. Each accumulation point minimises the corresponding convex subproblem, and since the original and approximating functions have the same first derivatives there, we can then deduce the KKT conditions for the joint problem.

In practice, the convex subproblems are solved only approximately. Let $\upsilon_t\ge0$ denote the prescribed tolerance for the difference between the attained and minimum values of the subproblem objective at iteration $t$. Under the hypotheses of Theorem~\ref{thm:MM}, its conclusions continue to hold if we replace the minimiser in \eqref{eq:update} by any ${\bm{u}}_t\in\mathcal K({\bm{z}}_t)$ satisfying
\[
 H_n({\bm{u}}_t\mid {\bm{z}}_t)\le R_n({\bm{z}}_t),\qquad
 H_n({\bm{u}}_t\mid {\bm{z}}_t)-\min_{{\bm{u}}\in\mathcal K({\bm{z}}_t)}H_n({\bm{u}}\mid {\bm{z}}_t)
 \le\upsilon_t,\qquad \upsilon_t\to0.
\]

\noindent The first inequality ensures that the likelihood is nondecreasing. In order to verify the second inequality, let $D_t^{\rm dual}$ denote the objective value at a dual feasible point for the convex subproblem. By weak duality \citep[Section~5.2.2]{boyd2004},
\[
 0\le H_n({\bm{u}}_t\mid {\bm{z}}_t)-\min_{{\bm{u}}\in\mathcal K({\bm{z}}_t)} H_n({\bm{u}}\mid {\bm{z}}_t)
 \le H_n({\bm{u}}_t\mid {\bm{z}}_t)-D_t^{\rm dual}.
\]
\noindent For example, we may take $\upsilon_t=\upsilon_0/(t+1)$, for some $\upsilon_0>0$, and stop the subproblem solver once the primal iterate is feasible, $H_n({\bm{u}}_t\mid {\bm{z}}_t)\le R_n({\bm{z}}_t)$ and the primal--dual gap on the right-hand side is at most $\upsilon_t$. This stopping rule requires a feasible dual point. In particular, feasibility of the primal iterate and an increase in the likelihood do not suffice to establish that the subproblem error is at most $\upsilon_t$.

\subsection{Consistency of a computed fit}\label{sec:fitgap}

In Theorem~\ref{thm:MM} we let the number of iterations tend to infinity with the observations held fixed, whereas in Section~\ref{sec:statistics} it is the number of observations that tends to infinity. To relate the two results, let $\widehat{{\bm{\theta}}}_n\in\Theta$ be any measurable estimate returned by a fitting procedure and put
\[
 \delta_n=R_n(\widehat{\bm{\theta}}_n)-\min_{{\bm{\theta}}\in\Theta}R_n({\bm{\theta}}).
\]

\noindent Adding and subtracting the empirical risks of $\widehat{\bm{\theta}}_n$ and any ${\bm{\theta}}\in\mathcal A$ and bounding each of the two deviations by $U_n$ gives
\begin{equation}\label{eq:gap}
 0\le R(\widehat{\bm{\theta}}_n)-\min_\Theta R\le \delta_n+2U_n.
\end{equation}

\noindent Observe that $\delta_n$ is the difference between the empirical risk of the computed fit and the global minimum of $R_n$ over $\Theta$. If $L_n$ is a lower bound on this minimum, then $\delta_n\le R_n(\widehat{{\bm{\theta}}}_n)-L_n$. A lower bound on the minimum of $H_n(\cdot\mid {\bm{z}}_t)$ over $\mathcal K({\bm{z}}_t)$ can be used to control $\upsilon_t$, but need not tell us anything about $\delta_n$. For example, in Appendix~\ref{app:exact} we exhibit a sample for which the iteration remains at a strictly suboptimal fit although we solve each subproblem exactly.

By \eqref{eq:gap}, $\dist(\widehat{{\bm{\theta}}}_n,\mathcal A)\le\omega(\delta_n+2U_n)$. Thus, if $\delta_n\to0$ in probability or almost surely, then $\dist(\widehat{{\bm{\theta}}}_n,\mathcal A)\to0$ in probability or almost surely, respectively. By continuity of the density and mode mappings, the analogous conclusions hold for the fitted density and its set of modes.

\section{Simulation study and illustration}\label{sec:simulations}

We now return to the two ways of clustering observations discussed in Section~\ref{sec:introduction}. For a mixture of three bivariate Gaussian densities with a common unknown covariance matrix, when do the constrained and ordinary fits allocate an observation to different components? Further, for a given constrained fit, when do we allocate an observation to a mode other than that of the component with the largest posterior probability?

\subsection{Fitting and clustering the observations}\label{sec:procedure}

To address the first question, we fit each mixture via the constrained MM and ordinary EM algorithms, starting from the same density and performing the same number of updates. For the constrained MM algorithm, we fix ${\bm{M}}_j={\bm{I}}_2$, $\nu_j=2$ and $(\beta,\zeta)=(0.99,0.01)$. We note that this choice can restrict the family of Section~\ref{sec:fitting}, since the squared distance between any two whitened means must be at least $6.01$.

For the constrained fits, we take $U_{11},U_{22}\in[0.3,3]$, $U_{12}\in[-2,2]$ and $U_{21}=0$. We restrict each coordinate of ${\bm{v}}_j$ to $[-8,8]$ and take $\alpha_j\in[-3,3]$ and $r_j\in[0.01,1]$ for each $j$, with $\alpha_3=0$. Further, we use the fixed budgets above and impose the unsquared separation constraint in place of \eqref{eq:innersep}. That is, for each ordered pair $(j,h)$, put $r=r_j$, ${\bm{\delta}}={\bm{\delta}}_{jh}$ and let ${\bm{e}}_t={\bm{\delta}}_t/\|{\bm{\delta}}_t\|$ denote the unit vector in the direction of the current displacement. We require that
\[
 \left\|\left(\sqrt{3+\zeta},r,\sqrt{2}/r\right)\right\|_2\le {\bm{e}}_t^\top{\bm{\delta}}.
\]
For these fixed budgets, the left-hand side is convex in $r>0$, since each coordinate is nonnegative and convex and the Euclidean norm is nondecreasing in each coordinate on the nonnegative orthant. The right-hand side is the tangent to $\|{\bm{\delta}}\|$ at ${\bm{\delta}}_t$ and thus bounds $\|{\bm{\delta}}\|$ from below. Hence, the constraint is convex, implies the unsquared separation inequality, and agrees with it in value and first derivatives at the current iterate.

In both examples, we take $\chi=0.02$, $\kappa=25$ and, for numerical stability, $\lambda_t=0.9$ in \eqref{eq:update}. That is, at each MM iteration we move a proportion $\lambda_t$ of the way from the current iterate towards the computed solution of the convex subproblem. We initialise the algorithms with equal mixing proportions, ${\bm{U}}={\bm{I}}_2$ and a minimum distance of $3.5$ between the means. For the constrained MM algorithm, we obtain a feasible initial value by setting
\[ r_j=0.6,\qquad {\bm{c}}_j={\bm{0}},\qquad a_{jh}=A_{jh}(0.6)+10^{-5},\qquad {\bm{\Lambda}}_{jh}={\bm{\delta}}_{jh}{\bm{\delta}}_{jh}^\top+0.01 {\bm{I}}_2.\]
At each MM iteration we solve the convex subproblem numerically and set the computed values of $U_{21}$ and $\alpha_3$ to zero to enforce, respectively, the upper triangular form of ${\bm{U}}$ and the choice of the third component as the reference for the mixing proportions.

Denoting the resulting numerical solution of the convex subproblem by $\widetilde{{\bm{u}}}_t$, we take ${\bm{z}}_{t+1}=0.1{\bm{z}}_t+0.9\widetilde{{\bm{u}}}_t$. We then check \eqref{eq:exactlift} and record the log likelihood at each iteration. In the ordinary EM algorithm, we update the mixing proportions and means in the usual way, and we estimate the common covariance matrix by pooling the posterior-weighted sums of squares and cross products about the updated means and dividing by the sample size.

For the second comparison, we use the same constrained fit to allocate each observation in two ways. Under the MAP rule, we allocate ${\bm{X}}_i$ to the component
\[ \argmax_{j\in[K]} \tau_j({\bm{U}}{\bm{X}}_i),\]
breaking ties in favour of the smallest index. Under the modal clustering rule, we start \eqref{eq:modeiteration} at ${\bm{y}}^{(0)}={\bm{U}}{\bm{X}}_i$ and allocate ${\bm{X}}_i$ to a mode if the sequence converges to it. By Theorem~\ref{thm:modes}, we can make this allocation whenever an iterate enters one of the balls.

If ${\bm{U}}{\bm{X}}_i\in\mathbb B_j$, then $\tau_j({\bm{U}}{\bm{X}}_i)>1/2$ by \eqref{eq:invariance} and the sequence converges to mode $j$. Thus, the two rules agree for observations starting in the ball. However, if the sequence first enters $\mathbb B_j$ at a subsequent iteration, another component may have been selected by the MAP rule at ${\bm{X}}_i$, thus yielding a disagreement.

For each final constrained fit, we found that the sequence of mean shift iterates in \eqref{eq:modeiteration} entered one of the balls for every observation. To compare MAP and modal allocations from the same fit, we associate each component with its own mode. In contrast, to compare allocations $a_i$ and $b_i$ from two fits, we permute the labels to minimise the number of disagreements. Equivalently, for two fits, the allocation accuracy is one minus the minimum misclassification error over label permutations, i.e.,
\[
 \max_{\sigma\in\Pi_K}\frac1n\sum_{i=1}^n
 \mathbf 1\{a_i=\sigma(b_i)\},
\]
where $\Pi_K$ is the set of permutations of $[K]$.

\subsection{Simulated observations}

We generated 20 independent samples, each consisting of 150 IID observations from the mixture of Section~\ref{sec:triangle}. That is, for each sample, we took
\[ {\bm{\mu}}_j=\frac{2.8}{\sqrt 3} \begin{pmatrix}\cos(2\pi(j-1)/3)\\ \sin(2\pi(j-1)/3)\end{pmatrix}, \qquad {\bm{\Sigma}}={\bm{I}}_2,\qquad \pi_j=\tfrac13,\quad j\in[3],\]
and initialised the means by replacing $2.8$ by $3.5$ in the expression for ${\bm{\mu}}_j$. After ten updates of each algorithm, we compared the resulting MAP allocations to the generating component labels via the adjusted Rand index of \citet{hubert1985}.

\begin{table}[!htb]
\centering\small
\caption{Mean log likelihood per observation and adjusted Rand index over the 20 samples after ten updates. The adjusted Rand index compares the MAP allocations to the generating component labels. Differences are computed for each sample by subtracting the ordinary EM result from the constrained MM result. Monte Carlo standard errors are given in parentheses.}
\label{tab:sim}
\begin{tabular}{lrr}
\toprule
Algorithm & Log likelihood per observation & Adjusted Rand index\\
\midrule
Constrained MM & $-3.5535\ (0.0185)$ & $0.6056\ (0.0155)$\\
Ordinary EM    & $-3.5412\ (0.0182)$ & $0.5865\ (0.0136)$\\
Difference & $-0.0123\ (0.0022)$ & $0.0191\ (0.0079)$\\
\bottomrule
\end{tabular}
\end{table}

From Table~\ref{tab:sim}, we observe that the mean log likelihood per observation after ten updates was higher for the ordinary EM algorithm than for the constrained MM algorithm. In fact, the log likelihood was higher for the ordinary EM algorithm in each of the 20 samples, with differences per observation ranging from $2.04\times10^{-6}$ to $0.03647$ in its favour. Since the parameter space for the ordinary EM algorithm contains that for the constrained MM algorithm, we would expect the maximum log likelihood to be at least as large in the former case. However, this inclusion does not imply an ordering of the log likelihoods after a fixed number of updates.

\begin{figure}[!htb]
\centering
\includegraphics[width=\linewidth]{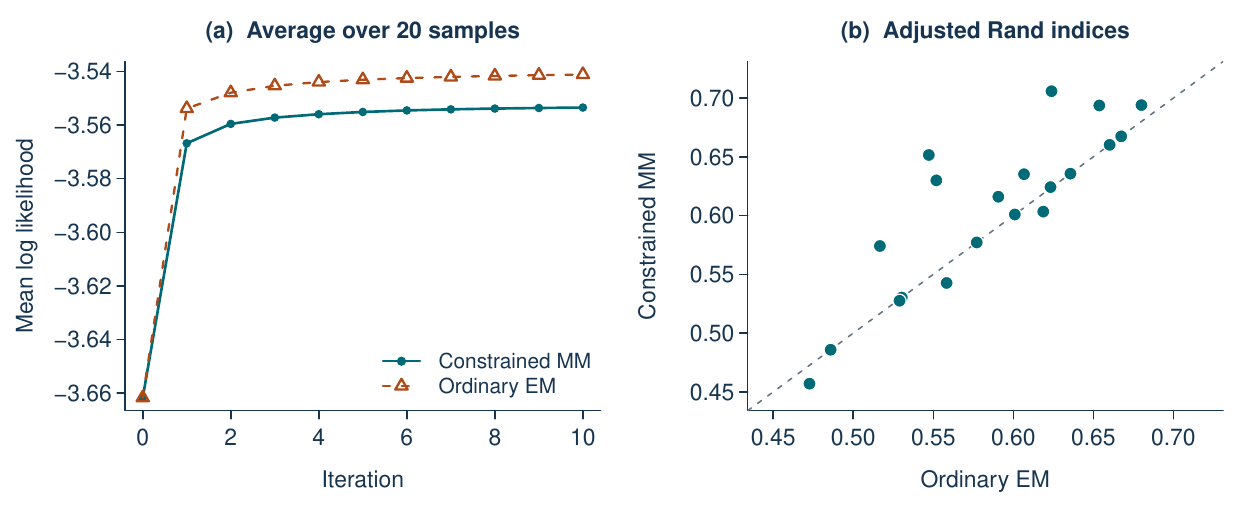}
\caption{Mean log likelihood per observation at each update (left) and adjusted Rand indices for MAP allocations after ten updates (right). A point above the diagonal favours the constrained MM algorithm.}
\label{fig:sim}
\end{figure}

On average, the two algorithms allocated $3.2$ of the 150 observations per sample to different components, and in seven of the 20 samples, they provided the same partition. Of the remaining 13 samples, the adjusted Rand index was higher for the constrained MM algorithm in nine samples and for the ordinary EM algorithm in four (Figure~\ref{fig:sim}).

For each of the 20 constrained fits, we further compared the modal allocations to the MAP allocations and observed that the two rules differed for $2.1$ observations per sample, on average. Comparing the modal allocations to the generating component labels yields a mean adjusted Rand index of $0.5942$ (Monte Carlo standard error $0.0139$).

\subsection{The \texttt{iris} data}\label{sec:iris}

Returning to the introductory example, we now consider the clustering of the 150 flowers in the \texttt{iris} data set supplied with R \citep{anderson1935,fisher1936}. The data set contains 50 flowers of each of three species. In fitting the mixtures, we used only the sepal lengths and widths, measured in centimetres, and reserved the species labels for assessing the allocations.

We centred the measurements and applied the $K$-means algorithm \citep{hartiganwong1979} with $K=3$ and 30 random starts. We then took the three cluster centres, in increasing order of sepal length, as the initial means. Let $d_{\min}$ denote the smallest Euclidean distance between two of these centres. In order that the minimum distance between the initial means be the same as in the simulations, we multiplied both the centred observations and the centres by $3.5/d_{\min}$. For the \texttt{iris} data, $d_{\min}\approx1.063116$ and thus $3.5/d_{\min}\approx3.2922$. We impose the coordinate bounds on the mixture parameters in the rescaled coordinates. At each subsequent iteration, we whiten the rescaled observations using the current estimate of ${\bm{U}}$.

\begin{figure}[!htb]
\centering
\includegraphics[width=\linewidth]{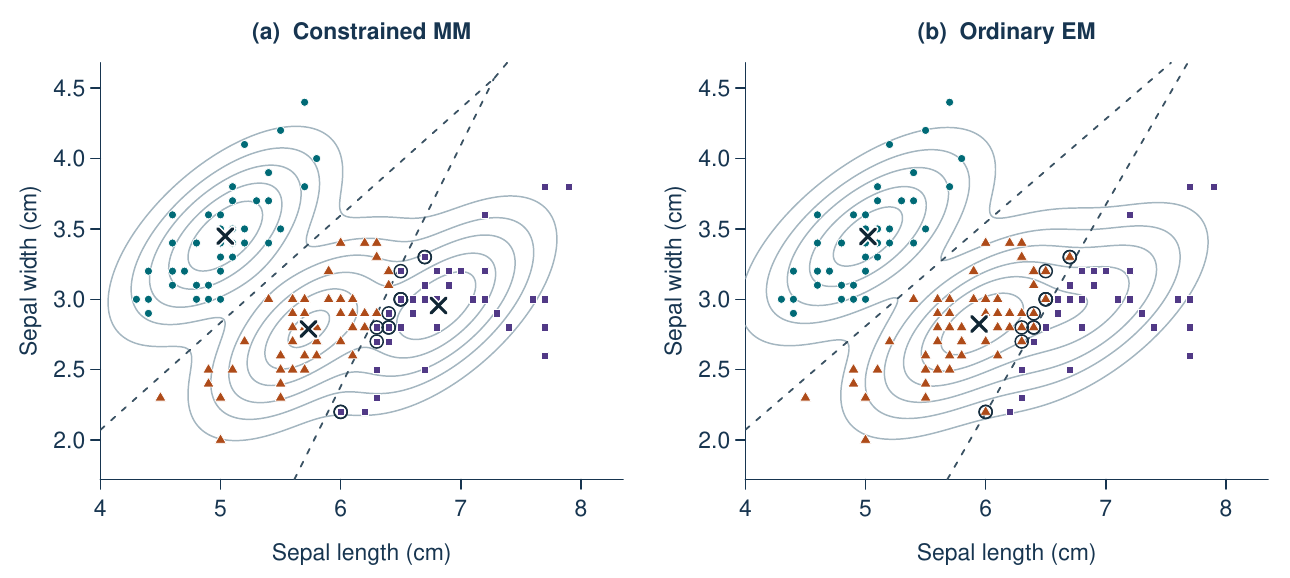}
\caption{Clustering of the \texttt{iris} data after 25 updates. Colours and plotting symbols indicate the components of largest posterior probability. Dashed lines separate their allocation regions. Rings identify observations whose allocations differ between the fits. Crosses mark the three modes of the constrained fit and the two maxima located for the ordinary EM fit. The curves are density contours.}
\label{fig:iris}
\end{figure}

From Figure~\ref{fig:iris}, we observe that the MAP allocations obtained via the two algorithms differed for 13 of the 150 flowers after 25 updates. The constrained MM algorithm allocated all 13 flowers to the third component, whereas the ordinary EM algorithm allocated them to the second component. For components 1, 2 and 3, the constrained MM and ordinary EM fits gave cluster sizes of $(49,54,47)$ and $(49,67,34)$, respectively. The corresponding adjusted Rand indices relative to the species labels were $0.5461$ and $0.4996$. Starting from $-1.82786$, the log likelihood per observation on the original scale increased to $-1.59376$ and $-1.57316$, respectively.

For the constrained fit, the locations of the three modes, in centimetres, were approximately
\[ (5.040,3.449)^\top,\qquad (5.732,2.789)^\top,\qquad (6.815,2.956)^\top,\]
\noindent with the modal and posterior allocations agreeing for all 150 flowers. For the ordinary EM fit, the squared distance between the second and third whitened means was $d_{23}^2\approx5.608$, compared with $9.062$ for the constrained fit. Since $5.608<6.01$, the ordinary EM fit did not satisfy the separation condition for the fixed budgets.

To locate the modes of the ordinary EM fit, we started \eqref{eq:modeiteration} at each of the 150 observations and at each of the three fitted means. In each case, we stopped when successive iterates differed by less than $10^{-12}$ in whitened coordinates. On the original measurement scale, this yielded two distinct numerical solutions at approximately $(5.020,3.446)^\top$ and $(5.946,2.825)^\top$. At both points the Hessian of the log density was negative definite. Since a stationary point with this property is a strict local maximum, the calculation provides numerical evidence for two modes. However, whether there are further modes cannot be determined from these starting points alone.

\FloatBarrier
\section{Conclusions}\label{sec:conclusion}

We have established sufficient conditions under which a Gaussian mixture with a common covariance matrix has precisely one mode per component. For each component, our conditions identify an ellipsoid containing its mode. If an observation lies in this ellipsoid, then the MAP rule allocates it to the component and the mean shift iteration allocates it to the corresponding mode. Thus, the two rules can disagree only outside these ellipsoids, as we observed in some of our simulations. For the constrained fit to the \texttt{iris} data, the two rules agreed for all 150 flowers, whereas the MAP allocations obtained via the constrained and ordinary fits differed for 13 flowers.

We have also shown how to impose the modal conditions in the course of maximum likelihood estimation, without first locating the modes. For IID observations with finite second moments and a fixed compact parameter space, the constrained maximum likelihood estimators approach the set of population minimisers of $R$ almost surely. For a fixed sample, under the stated constraint qualification, the MM iterates approach the set of stationary points of $R_n$ on $\mathcal Z$. If the stationary points at the attained value are isolated, the iterates converge to a single such point. In order to apply the consistency result to a computed fit, we must also control the difference between its average negative log likelihood and the global minimum of $R_n$ over $\Theta$. It would therefore be useful to obtain lower bounds on $\min_{\Theta}R_n$ that exploit the separation of the means.

Finally, when the covariance matrices differ, we can no longer whiten all the components via a single linear transformation. Thus, we would need to modify our use of \eqref{eq:derivatives} in establishing both contraction and negative curvature. It remains to determine how much variation amongst the covariance matrices we can allow whilst retaining precisely one mode in each of the prescribed ellipsoids and none elsewhere.

\appendix

\section{Proofs for the modal conditions}\label{app:geometry}

\subsection{Location of a mode relative to its nearest mean}\label{app:coarse}

To establish \eqref{eq:coarse}, we first bound the dimension of the space spanned by the differences of the component means. Since the posterior probabilities sum to one, we have
\[
 {\bm{v}}_j-{\bm{T}}({\bm{y}})=({\bm{v}}_j-{\bm{v}}_1)-\sum_{h=2}^K\tau_h({\bm{y}})({\bm{v}}_h-{\bm{v}}_1),
\]
and thus the range of ${\bm{V}}({\bm{y}})$ is contained in the span of the $K-1$ differences on the right-hand side. At a mode, ${\bm{V}}({\bm{y}})\preceq {\bm{I}}_p$ and ${\bm{T}}({\bm{y}})={\bm{y}}$ by \eqref{eq:derivatives}. Hence, the trace of ${\bm{V}}({\bm{y}})$ is at most its rank, which is at most $q$. Since this trace is the posterior average of the squared distances from ${\bm{y}}$ to the component means, the smallest of these squared distances is at most $q$.

\subsection{Proof of Proposition~\ref{prop:matrix}}

\begin{proof}

Fix ${\bm{\tau}}\in\mathcal P_j(r_j)$ and let $J$ be a random variable with $\mathbb{P}(J=h)=\tau_h$, $h\in[K]$. By \eqref{eq:displacement}, the mean and covariance matrix of ${\bm{v}}_J-{\bm{v}}_j$ are ${\bm{m}}_j({\bm{\tau}})$ and ${\bm{V}}_j({\bm{\tau}})$, respectively. We now consider the second moment matrix about ${\bm{c}}_j$, since this matrix is linear in ${\bm{\tau}}$. Multiplying \eqref{eq:matrix1} by $\tau_j$ and each inequality in \eqref{eq:matrix2} by the corresponding $\tau_h$, and adding the resulting inequalities, we obtain
\begin{align*}
 &\tau_j{\bm{c}}_j{\bm{c}}_j^\top+
 \sum_{\substack{1\le h\le K\\h\ne j}}\tau_h({\bm{\delta}}_{jh}-{\bm{c}}_j)({\bm{\delta}}_{jh}-{\bm{c}}_j)^\top
 \\ &\qquad\preceq \beta {\bm{I}}_p+
 \sum_{\substack{1\le h\le K\\h\ne j}}\{\tau_h-A_{jh}(r_j)\tau_j\}{\bm{\Lambda}}_{jh}
 \preceq\beta {\bm{I}}_p,
\end{align*}
where the last inequality follows from $\tau_h\le A_{jh}(r_j)\tau_j$ and ${\bm{\Lambda}}_{jh}\succeq{\bm{0}}$. By centring at the mean displacement, we can write the second moment matrix on the left-hand side as
\[
 {\bm{V}}_j({\bm{\tau}})+\{{\bm{m}}_j({\bm{\tau}})-{\bm{c}}_j\}\{{\bm{m}}_j({\bm{\tau}})-{\bm{c}}_j\}^\top,
\]
which dominates ${\bm{V}}_j({\bm{\tau}})$ in the L\"owner ordering.
\end{proof}

\subsection{The two trace bounds}

\noindent At a mode, the negative semidefiniteness of the Hessian of $\log\gamma$ provides a bound on the covariance matrix irrespective of the location of the mode. For weights in $\mathcal P_j(r_j)$, we have the sharper bound of Proposition~\ref{prop:matrix}. In order to bound the trace in each case, put
\[
 \psi_j=\sum_{\substack{1\le h\le K\\h\ne j}}A_{jh}(\sqrt q)
                   {\bm{\delta}}_{jh}^\top({\bm{I}}_p-{\bm{M}}_j){\bm{\delta}}_{jh},
\]

\noindent and let ${\bm{y}}$ be a mode and ${\bm{v}}_j$ a nearest mean to ${\bm{y}}$. Since $\|{\bm{y}}-{\bm{v}}_j\|\le\sqrt q$ by \eqref{eq:coarse}, we have $\tau_h({\bm{y}})\le A_{jh}(\sqrt q)\tau_j({\bm{y}})\le A_{jh}(\sqrt q)$ for each $h\ne j$. Furthermore, by premultiplying and postmultiplying ${\bm{V}}({\bm{y}})\preceq {\bm{I}}_p$ by ${\bm{M}}_j^{1/2}$ and taking traces, we obtain
\[
 \tr\bigl({\bm{M}}_j{\bm{V}}({\bm{y}})\bigr)\le\tr {\bm{M}}_j,
\]
where we have used the invariance of the trace under cyclic permutations of the factors.
\noindent Since ${\bm{I}}_p-{\bm{M}}_j\succeq{\bm{0}}$, the term $-({\bm{y}}-{\bm{v}}_j)^\top({\bm{I}}_p-{\bm{M}}_j)({\bm{y}}-{\bm{v}}_j)$ is nonpositive. Substituting for ${\bm{V}}({\bm{y}})$ from \eqref{eq:displacement} and omitting this term, we obtain
\[
 \tr\bigl(({\bm{I}}_p-{\bm{M}}_j){\bm{V}}({\bm{y}})\bigr)
 \le\sum_{\substack{1\le h\le K\\h\ne j}}\tau_h({\bm{y}}){\bm{\delta}}_{jh}^\top({\bm{I}}_p-{\bm{M}}_j){\bm{\delta}}_{jh}
 \le\psi_j.
\]

\noindent By adding the two trace inequalities and observing that $\psi_j\le\psi_j/\beta$, we obtain from \eqref{eq:budget} that
\begin{equation}\label{eq:traceatmode}
 \tr {\bm{V}}({\bm{y}})\le\tr {\bm{M}}_j+\psi_j\le\nu_j.
\end{equation}

For ${\bm{\tau}}\in\mathcal P_j(r_j)$, we again have $\tau_h\le A_{jh}(\sqrt q)$ for $h\ne j$, since $r_j\le1\le\sqrt q$ and $A_{jh}$ is increasing. However, by Proposition~\ref{prop:matrix}, we now have ${\bm{V}}_j({\bm{\tau}})\preceq\beta {\bm{I}}_p$ and thus $\tr({\bm{M}}_j{\bm{V}}_j({\bm{\tau}}))$ is bounded above by $\beta\tr {\bm{M}}_j$. Combining this with the earlier bound on the complementary part of the trace gives
\begin{equation}\label{eq:traceonpoly}
 \tr{\bm{V}}_j({\bm{\tau}})
 \le\beta\tr {\bm{M}}_j+\psi_j
 \le\beta\nu_j.
\end{equation}

\noindent To prove the spectral formula \eqref{eq:spectralbudget}, we express the left-hand side of \eqref{eq:budget} in terms of ${\bm{W}}_j$ as
\[
 \tr {\bm{M}}_j+\beta^{-1}\tr\bigl(({\bm{I}}_p-{\bm{M}}_j){\bm{W}}_j\bigr)
 =\beta^{-1}\tr {\bm{W}}_j+\tr\bigl({\bm{M}}_j({\bm{I}}_p-{\bm{W}}_j/\beta)\bigr).
\]

\noindent In an orthonormal basis of eigenvectors of ${\bm{W}}_j$, only the diagonal entries of ${\bm{M}}_j$ contribute to the last trace, with coefficient $1-\lambda_\ell({\bm{W}}_j)/\beta$ for the $\ell$th entry. Since these diagonal entries lie in $[0,1]$, we minimise the trace by setting the $\ell$th diagonal entry to one if $\lambda_\ell({\bm{W}}_j)>\beta$ and to zero otherwise. The diagonal matrix thus obtained is feasible. By imposing the lower bound of one on the budget, we obtain \eqref{eq:spectralbudget}, where the upper bound follows from $\rank {\bm{W}}_j\le q$.
\subsection{Coverage of every local maximum}

We now show that no mode can lie outside the prescribed balls. To this end, let ${\bm{y}}$ be an arbitrary mode, let ${\bm{v}}_j$ be a nearest mean and put $w=\|{\bm{y}}-{\bm{v}}_j\|^2$. Since ${\bm{T}}({\bm{y}})={\bm{y}}$, it follows from \eqref{eq:traceatmode} that
\[
 w\le\sum_{h=1}^{K}\tau_h({\bm{y}})\|{\bm{y}}-{\bm{v}}_h\|^2=\tr {\bm{V}}({\bm{y}})\le\nu_j.
\]

To relate $w$ to the posterior probability of component $j$, let $\mathbb{P}(J=h)=\tau_h({\bm{y}})$ and condition on whether $J=j$. Since $\mathbb{E}({\bm{v}}_J)={\bm{y}}$, the two conditional means of ${\bm{v}}_J$ differ by $({\bm{y}}-{\bm{v}}_j)/(1-\tau_j({\bm{y}}))$. By the law of total covariance, ${\bm{V}}({\bm{y}})$ dominates the covariance matrix of the conditional means. That is,
\[
 {\bm{V}}({\bm{y}})\succeq\frac{\tau_j({\bm{y}})}{1-\tau_j({\bm{y}})}({\bm{y}}-{\bm{v}}_j)({\bm{y}}-{\bm{v}}_j)^\top.
\]

\noindent Then, by evaluating the covariance inequality in the direction ${\bm{y}}-{\bm{v}}_j$ and using ${\bm{V}}({\bm{y}})\preceq {\bm{I}}_p$, we have $\tau_j({\bm{y}})w\le1-\tau_j({\bm{y}})$, which also holds when $w=0$. Thus $1-\tau_j({\bm{y}})\ge w/(1+w)$. Next, by calculating the second moment about ${\bm{v}}_j$, we have
\[
 \tr {\bm{V}}({\bm{y}})=\sum_{\substack{1\le h\le K\\h\ne j}}\tau_h({\bm{y}})d_{jh}^2-w
 \ge D_j^2(1-\tau_j({\bm{y}}))-w
 \ge\frac{D_j^2w}{1+w}-w.
\]

By combining this lower bound on the trace with \eqref{eq:traceatmode} and multiplying by $1+w>0$, we obtain
\begin{equation}\label{eq:coveragequadratic}
 P_j(w)=w^2-(D_j^2-\nu_j-1)w+\nu_j\ge0,
\end{equation}
and since $0<r_j\le1$ and $\nu_j\ge1$ imply $r_j^2+\nu_j/r_j^2\ge\nu_j+1$, it follows from \eqref{eq:separation} that $D_j^2\ge2(\nu_j+1)+\zeta$. Evaluating $P_j$ at $r_j^2$ and $\nu_j$, we obtain
\[
 P_j(r_j^2)\le-\zeta r_j^2<0,\qquad
 P_j(\nu_j)=\nu_j\{2(\nu_j+1)-D_j^2\}<0.
\]

\noindent Thus $r_j^2$ and $\nu_j$ both lie strictly between the roots of $P_j$. Since $w\le\nu_j$ and $P_j(w)\ge0$, $w$ cannot exceed the smaller root. By \eqref{eq:rho},
\[
 \|{\bm{y}}-{\bm{v}}_j\|\le\rho(D_j,\nu_j)<r_j,
\]
and therefore every local maximum lies in the interior of one of the pairwise disjoint balls $\mathbb B_j$.
\subsection{Invariance and contraction}

Having excluded modes outside the balls, we must now show that each ball contains a mode. We first establish that, for every choice of weights in $\mathcal P_j(r_j)$, component $j$ has more weight than all the other components combined.

Fix $j$, put $S=\sum_{\substack{1\le h\le K\\h\ne j}}A_{jh}(r_j)$ and write ${\bm{m}}={\bm{m}}_j({\bm{\tau}})$ and ${\bm{V}}={\bm{V}}_j({\bm{\tau}})$. Suppose, to the contrary, that $S\ge1$. Then we can assign exactly half the weight to component $j$ by taking
\[
 \tau_j=\tfrac12,\qquad \tau_h=A_{jh}(r_j)/(2S),\quad h\ne j,
\]
\noindent where these weights belong to $\mathcal P_j(r_j)$ since $\tau_h/\tau_j=A_{jh}(r_j)/S\le A_{jh}(r_j)$. Let $J$ have these probabilities. Since $\tau_j=1/2$, conditioning on whether $J=j$ gives ${\bm{V}}\succeq {\bm{m}}{\bm{m}}^\top$. By Proposition~\ref{prop:matrix}, ${\bm{V}}\preceq\beta {\bm{I}}_p$, and thus $\|{\bm{m}}\|^2\le\beta$, and hence
\[
 \tr{\bm{V}}=\sum_{\substack{1\le h\le K\\h\ne j}}\tau_h d_{jh}^2-\|{\bm{m}}\|^2
           \ge D_j^2/2-\beta,
\]
\noindent and by separation, $D_j^2/2-\beta>\beta\nu_j$, contradicting \eqref{eq:traceonpoly}. Thus $S<1$ and $\tau_j\ge(1+S)^{-1}>1/2$ throughout $\mathcal P_j(r_j)$.

Now fix ${\bm{\tau}}\in\mathcal P_j(r_j)$ and put $s=(1-\tau_j)/\tau_j$. Since $\tau_h/\tau_j\le A_{jh}(r_j)$ for each $h\ne j$, we have $0\le s\le S<1$. When $s>0$, the same conditioning argument gives ${\bm{V}}\succeq {\bm{m}}{\bm{m}}^\top/s$, and therefore $\|{\bm{m}}\|^2\le\beta s$. The bound on the squared norm also holds when $s=0$, since then ${\bm{m}}={\bm{0}}$. Next, observe that the components other than $j$ have total weight $s/(1+s)$ and each of their means lies at distance at least $D_j$ from ${\bm{v}}_j$. Thus, upon bounding the trace as above and applying \eqref{eq:traceonpoly}, we obtain
\[
 \frac{D_j^2s}{1+s}-\beta s\le\beta\nu_j,
 \quad\text{or}\quad
 s^2-(D_j^2/\beta-\nu_j-1)s+\nu_j\ge0.
\]

\noindent Since $D_j^2>2\beta(\nu_j+1)$, the quadratic is negative at $s=1$ and thus its larger root exceeds one. Since $s<1$, it follows that $s$ cannot exceed the smaller root (i.e., $s\le\rho(D_j/\sqrt\beta,\nu_j)^2$). Consequently,
\[
 \|{\bm{m}}\|\le\sqrt\beta\,\rho(D_j/\sqrt\beta,\nu_j)
           <\rho(D_j,\nu_j)<r_j.
\]

\noindent The first strict inequality follows from $\beta<1$ and the strict decrease of $\rho(D,\nu_j)$ in $D$.

For ${\bm{y}}\in\mathbb B_j$, the posterior weights belong to $\mathcal P_j(r_j)$. In particular, $\tau_j({\bm{y}})>1/2$ and ${\bm{T}}({\bm{y}})={\bm{v}}_j+{\bm{m}}_j({\bm{\tau}}({\bm{y}}))$ lies in the interior of $\mathbb B_j$. Furthermore, by Proposition~\ref{prop:matrix}, $\|{\bm{J}}_{\bm{T}}({\bm{y}})\|_{\mathrm{op}}\le\beta$ on $\mathbb B_j$. Upon integrating ${\bm{J}}_{\bm{T}}$ along the line segment joining any two points of $\mathbb B_j$, we obtain the contraction inequality.

By the contraction mapping theorem \citep[Theorem~9.23]{rudin1976}, ${\bm{T}}$ has a unique fixed point in the closed ball $\mathbb B_j$ and the iterates converge to this point for each initial value in $\mathbb B_j$. At this fixed point, $\nabla^2\log \gamma\preceq-(1-\beta){\bm{I}}_p$, and thus we have a nondegenerate mode. Since the balls are disjoint and contain all the modes, this proves Theorem~\ref{thm:modes}.

\subsection{A scalar sufficient condition}\label{app:scalar}

For the examples in Section~\ref{sec:examples}, it is useful to have an explicit choice of the matrices in Proposition~\ref{prop:matrix}. For fixed $j$, write $A_h=A_{jh}(r_j)$, assume $S=\sum_{\substack{1\le h\le K\\h\ne j}}A_h<1$, and define the saturated weights by $\tau_j^*=(1+S)^{-1}$ and $\tau_h^*=A_h/(1+S)$ for $h\ne j$. Further, let ${\bm{c}}_j$ in \eqref{eq:matrix1} be the mean displacement under these weights and let $\Gamma$ be the trace of the corresponding covariance matrix. That is,
\[
 {\bm{c}}_j={\bm{m}}_j({\bm{\tau}}^*),\qquad
 \Gamma=\tr{\bm{V}}_j({\bm{\tau}}^*).
\]

\noindent If $\Gamma\le\beta$ and $d_{jh}>2\sqrt\beta$ for each $h\ne j$, take
\begin{equation}\label{eq:scalarwitness}
 {\bm{\Lambda}}_{jh}=\{\|{\bm{\delta}}_{jh}-{\bm{c}}_j\|^2-\beta\}{\bm{I}}_p.
\end{equation}

\noindent The resulting matrices then satisfy \eqref{eq:matrix1} and \eqref{eq:matrix2}.

Since $S>0$, conditioning on whether $J=j$ under the saturated weights gives ${\bm{V}}_j({\bm{\tau}}^*)\succeq {\bm{c}}_j{\bm{c}}_j^\top/S$ and $\|{\bm{c}}_j\|^2\le S\Gamma<\beta$. With $d_{jh}>2\sqrt\beta$, the reverse triangle inequality then yields $\lambda_h=\|{\bm{\delta}}_{jh}-{\bm{c}}_j\|^2-\beta>0$ for each $h\ne j$. By taking ${\bm{\Lambda}}_{jh}=\lambda_h {\bm{I}}_p$, we obtain \eqref{eq:matrix2} from $({\bm{\delta}}_{jh}-{\bm{c}}_j)({\bm{\delta}}_{jh}-{\bm{c}}_j)^\top\preceq\|{\bm{\delta}}_{jh}-{\bm{c}}_j\|^2{\bm{I}}_p$. Expanding the covariance at the saturated weights proves \eqref{eq:matrix1} since
\begin{align*}
 {\bm{c}}_j{\bm{c}}_j^\top+\sum_{\substack{1\le h\le K\\h\ne j}}A_h\lambda_h {\bm{I}}_p
 &\preceq\left\{\|{\bm{c}}_j\|^2+\sum_{\substack{1\le h\le K\\h\ne j}}A_h\|{\bm{\delta}}_{jh}-{\bm{c}}_j\|^2-\beta S\right\}{\bm{I}}_p\\
 &=\{(1+S)\Gamma-\beta S\}{\bm{I}}_p
 \preceq\beta {\bm{I}}_p.
\end{align*}

\subsection{Reduction to the mean span}

If all the means coincide, then \eqref{eq:separation} fails. We may therefore suppose that at least two means are distinct. For a fixed mixture, let $s$ be the dimension of the affine span of the whitened means, and choose a matrix ${\bm{Q}}$ whose columns form an orthonormal basis for the span of the mean differences. Writing ${\bm{v}}_j={\bm{b}}+{\bm{Q}}{\bm{a}}_j$, with ${\bm{b}}\perp\operatorname{col}({\bm{Q}})$ (i.e., ${\bm{b}}$ is perpendicular to the column space of ${\bm{Q}}$), we complete ${\bm{Q}}$ to an orthogonal matrix $({\bm{Q}},{\bm{Q}}_\perp)$. In this basis the last $p-s$ coordinates have the same distribution under each component and are independent of the first $s$ coordinates within each component and thus, as in \citet[Theorem~3.16]{nguyen2026modes}, we can write
\begin{equation}\label{eq:factorisation}
 \gamma({\bm{y}})=
 \phi_{p-s}\bigl({\bm{Q}}_\perp^\top({\bm{y}}-{\bm{b}});{\bm{0}},{\bm{I}}_{p-s}\bigr)
 \sum_{j=1}^{K}\pi_j\phi_s\bigl({\bm{Q}}^\top({\bm{y}}-{\bm{b}});{\bm{a}}_j,{\bm{I}}_s\bigr).
\end{equation}

\noindent In particular, when $s=p$, the first factor is absent. In reducing the dimension of the matrices, we nevertheless retain the original $q=\min(p,K-1)$ in $A_{jh}(\sqrt q)$. For any feasible choice in the original coordinates, replace ${\bm{c}}_j$, ${\bm{\Lambda}}_{jh}$ and ${\bm{M}}_j$ by ${\bm{Q}}^\top {\bm{c}}_j$, ${\bm{Q}}^\top{\bm{\Lambda}}_{jh}{\bm{Q}}$ and ${\bm{Q}}^\top {\bm{M}}_j{\bm{Q}}$, respectively. To see why the matrix inequalities are preserved, suppose that ${\bm{A}}\preceq {\bm{B}}$. Then, for any ${\bm{t}}\in\R^s$,
\[
 {\bm{t}}^\top {\bm{Q}}^\top({\bm{B}}-{\bm{A}}){\bm{Q}}{\bm{t}}
 =({\bm{Q}}{\bm{t}})^\top({\bm{B}}-{\bm{A}})({\bm{Q}}{\bm{t}})\ge0,
\]
\noindent so that ${\bm{Q}}^\top {\bm{A}}{\bm{Q}}\preceq {\bm{Q}}^\top {\bm{B}}{\bm{Q}}$. Furthermore, $\tr({\bm{Q}}^\top {\bm{M}}_j{\bm{Q}})\le\tr {\bm{M}}_j$ since ${\bm{M}}_j\succeq {\bm{0}}$ and ${\bm{Q}}{\bm{Q}}^\top\preceq {\bm{I}}_p$. As ${\bm{Q}}{\bm{Q}}^\top {\bm{\delta}}_{jh}={\bm{\delta}}_{jh}$, the residual quadratic forms in \eqref{eq:budget} are unchanged.

Conversely, given a feasible choice in $\R^s$, replace a vector ${\bm{c}}$ by ${\bm{Q}}{\bm{c}}$ and a matrix ${\bm{A}}$ by ${\bm{Q}}{\bm{A}}{\bm{Q}}^\top$. In the basis $({\bm{Q}},{\bm{Q}}_\perp)$, these replacements append zero coordinates to ${\bm{c}}$ and zero rows and columns to ${\bm{A}}$. On the orthogonal complement of the span of the mean differences, the two inequalities in Proposition~\ref{prop:matrix} therefore reduce to ${\bm{0}}\preceq\beta {\bm{I}}_{p-s}$ when $s<p$. The trace, distances, and upper bounds on the odds are unchanged. Thus, for a fixed mixture, the two feasibility problems are equivalent.

\subsection{A limit when the margins are relaxed}\label{app:relaxedmargins}

For the equal-weight mixture of $\mathrm N(-a,1)$ and $\mathrm N(a,1)$, with $a>1$, take $\nu_j=1$ and ${\bm{M}}_j={\bm{I}}_1$ for both components. The trace budget \eqref{eq:budget} then holds with equality. Put $b=\sqrt{a^2-1}$ and $r_0=a-b\in(0,1)$, so that
\[
 4a^2=2+r_0^2+r_0^{-2}.
\]

\noindent At the radius $r_0$, the separation condition \eqref{eq:separation} holds with equality when $\zeta=0$. For either component, the saturated odds and scalar variance at radius $r$ are
\[
 A(r)=\exp(-2a^2+2ar),\qquad
 \Gamma(r)=\frac{4a^2A(r)}{\{1+A(r)\}^2}
          =\frac{a^2}{\cosh^2\{a(a-r)\}}.
\]

\noindent We now seek a radius $r$ such that $2+r^2+r^{-2}<4a^2$ and $\Gamma(r)<1$.

To this end, observe that $\cosh^2(ab)\ge1+a^2b^2=a^2+(a^2-1)^2>a^2$, and thus $\Gamma(r_0)<1$. By continuity, we may increase $r$ slightly from $r_0$ and still have $\Gamma(r)<1$. Since $r^2+r^{-2}$ is strictly decreasing on $(0,1)$, for such an $r\in(r_0,1)$ we can then take
\[
 \zeta=\tfrac12\{4a^2-2-r^2-r^{-2}\}>0,
 \qquad \beta=\tfrac12\{1+\Gamma(r)\}<1.
\]

\noindent Now $r<1<a$ implies that $A(r)<1$. Furthermore, $2a>2\sqrt\beta$, and hence the construction in \eqref{eq:scalarwitness} applies to both components.

As $a$ decreases to one, $r_0<r<1$ implies that $r\to1$. Hence $\Gamma(r)\to1$, $\beta\to1$ and $0<\zeta\le2(a^2-1)\to0$. The mixture parameters therefore remain in a compact set for $a$ close to one, yet both modes tend to zero. To see why the modes coalesce, note that each mode satisfies $x=a\tanh(ax)$, so $|x|\le a$ and every subsequential limit as $a\downarrow1$ satisfies $x=\tanh x$. At $a=1$, the derivative of the log density is $\tanh x-x$, which is positive for $x<0$ and negative for $x>0$. It therefore follows that the only solution of $x=\tanh x$ is zero, where the second derivative of the log density also vanishes.

\section{Verification of the geometric examples}\label{app:comparisons}
\subsection{Component-specific radii}

We first verify the entries of Table~\ref{tab:radii}. Since $p=1$, we can take ${\bm{M}}_j={\bm{I}}_1$ and $\nu_j=1$ in \eqref{eq:budget}. Upon solving \eqref{eq:separation} for $r_j$, we obtain the smallest admissible value $\rho(\sqrt{D_j^2-\zeta},1)$ for each component. The largest of these three radii is the smallest common radius allowed by \eqref{eq:separation}.

With the component index $j$ fixed, write $a_h=\tau_h/\tau_j$, $\delta_h=v_h-v_j$, and $A_h=A_{jh}(r)$, taking sums over $h\ne j$. In these coordinates, the weight polytope is the box $0\le a_h\le A_h$. Put
\[
 s=1+\sum_{\substack{1\le h\le K\\h\ne j}} a_h,\qquad
 m=\frac{\sum_{\substack{1\le h\le K\\h\ne j}} a_h\delta_h}{s},\qquad
 V=\frac{\sum_{\substack{1\le h\le K\\h\ne j}} a_h\delta_h^2}{s}-m^2,
\]
\noindent and differentiate with respect to each odds coordinate to obtain
\[
 \frac{\partial V}{\partial a_h}
 =\frac{(\delta_h-m)^2-V}{s}.
\]
To determine the signs of these derivatives, write $B_* =\sum_{\substack{1\le h\le K\\h\ne j}} A_h|\delta_h|$ and $C_* =\sum_{\substack{1\le h\le K\\h\ne j}} A_h\delta_h^2$. Since $|m|\le B_*$ and $V\le C_*$ throughout the box, $B_*<\min_{h\ne j}|\delta_h|$ gives the lower bound $(|\delta_h|-B_*)^2-C_*$ for the numerator of each partial derivative. In the three common-radius boxes of Table~\ref{tab:radii}, $B_*$ is approximately $0.10491$, $0.10504$, and $0.30954$, respectively, and the corresponding minima of these lower bounds are approximately $8.06680$, $8.06559$, and $12.38137$. All partial derivatives are therefore positive, and remain positive on the local-radius boxes, each of which is contained in the corresponding common-radius box. Thus, in each box, $V$ is maximised by saturating the odds bounds (i.e., taking $\tau_j=(1+\sum_{\substack{1\le h\le K\\h\ne j}}A_h)^{-1}$ and $\tau_h=A_h\tau_j$).

To rule out every admissible common radius, it suffices to consider a single fixed vector of weights in the polytope for the third component. In particular, if we take $\tau_1=0$ and $\tau_2/\tau_3=0.077$, the bound $50\exp(-8+4r)$ exceeds $\tau_2/\tau_3$ even at $r=0.382$. Since the odds bound increases with the radius and the smallest admissible common radius exceeds $0.382$, these weights belong to $\mathcal P_3(r)$ for every admissible common radius. The variance at these weights is therefore $16(0.077)/(1.077)^2>1.06$, which rules out the matrix bounds of Proposition~\ref{prop:matrix}.

Upon taking $(r_1,r_2,r_3)=(0.383,0.383,0.269)$, we observe that the variances at the saturated weights are less than $0.30$, $0.30$ and $0.72$, respectively. For each component, the sum of the odds bounds is less than $0.05$ and each distance exceeds $2\sqrt\beta$, and hence \eqref{eq:scalarwitness} supplies the required matrices. Direct substitution then verifies \eqref{eq:separation}.

\subsection{A matrix bound where the scalar bound fails}

Consider three equally weighted Gaussian components whose means form an equilateral triangle, as in \citet{carreira2003}. Here, we use covariance ${\bm{I}}_2$ and side length $d=2.8$, and take
\[
 \beta=0.99,\qquad \zeta=0.01,\qquad
 r_j=0.68,\qquad \nu_j=2,\qquad {\bm{M}}_j={\bm{I}}_2.
\]
Choose one vertex as the origin and take the first axis to point towards the midpoint of the opposite side. The two displacements are
${\bm{\delta}}_\pm=(\sqrt3d/2,\pm d/2)^\top$,
and the corresponding odds have the same upper bound $A=A_{jh}(r_j)=\exp(-d^2/2+r_jd)=\exp(-2.016)\approx0.133187$.
At this vertex we use
\[
 {\bm{c}}=(0.51,0)^\top,\qquad
 {\bm{\Lambda}}_\pm=
 \begin{pmatrix}2.72&\pm2.70\\ \pm2.70&2.70\end{pmatrix}
\]
\noindent and rotate the same quantities to the other vertices. Observe that the right-hand side of \eqref{eq:matrix1} minus the left-hand side has minimum eigenvalue greater than $0.00536$, and that both multipliers have positive diagonal entries and determinant $0.054$. For each inequality in \eqref{eq:matrix2}, the right-hand side minus the left-hand side has determinant greater than $0.07448$ and a lower diagonal entry of $0.99+2.70-1.4^2=1.73>0$, and hence is positive definite. Further, the squared distance $d^2$ exceeds the right-hand side of \eqref{eq:separation} by more than $0.04234$.

For the saturated weights at radius $0.68$, the covariance matrix has eigenvalues approximately $0.976665$ and $0.412274$. Both eigenvalues are less than one, yet their sum exceeds one. Furthermore, reducing the radius cannot bring the trace below one while maintaining separation.

Indeed, with $\nu_j=2$ and $\zeta=0.01$, we require $r^2+2/r^2\le4.83$. Since the left-hand side decreases on $(0,1]$ and exceeds $4.83$ at $r=0.67$, we must have $r>0.67$. Expressing the trace at the saturated weights as a function of the common upper bound on the odds, we obtain
\[
 \Gamma(A)=\frac{d^2A(2+A)}{(1+2A)^2},\qquad
 \frac{\mathrm d\Gamma}{\mathrm dA}
 =\frac{2d^2(1-A)}{(1+2A)^3}>0,
\]
and observe that $A=\exp(-d^2/2+rd)$ satisfies $1/10<\exp(-2.1)<A\le\exp(-1.12)<1$ for these radii, and thus $\Gamma(A)>\Gamma(1/10)=343/300>1$. With the budget and separation margin fixed as above, no admissible radius gives the scalar trace bound for any $\beta<1$.

To locate the modes in Figure~\ref{fig:triangle}, we start \eqref{eq:modeiteration} at ${\bm{y}}^{(0)}={\bm{v}}_j$ for each $j\in[3]$ and stop at the first $l$ for which $\|{\bm{y}}^{(l+1)}-{\bm{y}}^{(l)}\|<10^{-14}$. In each case, the criterion was met at $l+1=25$. Theorem~\ref{thm:modes} applied to these starting points ensures convergence to a different mode for each choice of $j$.

For comparison, take the classes in \citet[Theorem~4.8(b)]{bozorgnia2026} to be point masses at the ${\bm{v}}_j$ and the Gaussian smoothing bandwidth to be one in data coordinates. Write $\Delta$ and $D$ for the minimum and maximum interpoint distances, respectively, and $w$ for the smallest weight. Equation~(14) of that paper requires
\[
 4(K-1)D/\Delta^2\le\Delta/2,\qquad
 (K-1)w^{-1}\exp(-\Delta^2/4)<1/(4D^2).
\]
Replacing the maximum distance by the minimum in the first inequality gives $\Delta^2\ge8(K-1)$. We now show that, if both displayed inequalities hold, Theorem~\ref{thm:modes} applies with $(\beta,\zeta)=(0.99,0.01)$. To verify the budget and separation conditions, take $r_j=1/\sqrt2$, $\nu_j=q$ and let ${\bm{M}}_j$ project onto the span of the mean differences. Since its rank is at most $q$ and the residuals are zero, \eqref{eq:budget} holds. Separation then follows from $3q+1.51\le8(K-1)$.

It remains to verify the matrix inequalities. To this end, take ${\bm{c}}_j={\bm{0}}$ and ${\bm{\Lambda}}_{jh}={\bm{\delta}}_{jh}{\bm{\delta}}_{jh}^\top$. Then \eqref{eq:matrix2} holds and, since $d_{jh}\ge\sqrt8$, we have $A_{jh}(r_j)\le w^{-1}\exp(-\Delta^2/4)$. The largest eigenvalue on the left-hand side of \eqref{eq:matrix1} is therefore at most $D^2(K-1)w^{-1}\exp(-\Delta^2/4)<1/4$, and thus \eqref{eq:matrix1} holds.

\subsection{The local trace budgets}

To illustrate the role of the local trace budget, take equal weights, covariance ${\bm{I}}_2$, and means
\[
 (0,0),\qquad(2.3,0),\qquad(0,20).
\]
Set $\beta=0.95$, $\zeta=0.01$, $\nu_j=1.001$, and
$(r_1,r_2,r_3)=(0.6,0.6,0.06)$. We let ${\bm{M}}_j$ project onto the horizontal axis for each of the first two components and onto the vertical axis for the isolated third component.

For each pair involving the third component, $20\le d_{jh}$ and $d_{jh}^2\le405.29$. Thus, for $0\le s\le\sqrt2$,
\[
 A_{jh}(s)\le\exp(-d_{jh}^2/2+1.5d_{jh})\le e^{-170}.
\]
\noindent For $(j,h)=(1,2)$ and $(2,1)$, the displacements ${\bm{\delta}}_{jh}$ are $(2.3,0)^\top$ and $-(2.3,0)^\top$, respectively. Since ${\bm{M}}_j$ projects onto the horizontal axis in both cases, $({\bm{I}}_2-{\bm{M}}_j){\bm{\delta}}_{jh}={\bm{0}}$. Thus, the corresponding terms in \eqref{eq:budget} vanish and each residual sum before division by $\beta$ is at most $2(406)e^{-170}<10^{-45}$. Hence, as $\tr{\bm{M}}_j=1$ and $\nu_j=1.001$, \eqref{eq:budget} holds. Direct substitution in \eqref{eq:separation} then gives
\[
 1.001+1+0.01+r_j^2+1.001/r_j^2
 <\begin{cases}5.152<5.29,&j=1,2,\\281<400,&j=3.\end{cases}
\]

For $(j,h)=(1,2)$ and $(2,1)$, the bound on the odds is $A=e^{-1.265}<0.283$, as can be seen by retaining the terms of degrees zero to five in the exponential series for $e^{1.265}$. At the saturated weights, we have
\[
 \tr {\bm{V}}_j({\bm{\tau}}^*)=\sum_{h<k}\tau_h^*\tau_k^*d_{hk}^2.
\]
\noindent For $j=1,2$, we have $\tau_1^*\tau_2^*d_{12}^2\le5.29A/(1+A)^2<0.910$, and each of the other two terms is bounded by $406e^{-170}$. For $j=3$, this bound applies to all three terms. Hence each trace is less than $0.911<\beta$, and since the sum of the odds bounds is less than $0.284$ and each distance exceeds $2\sqrt\beta$, \eqref{eq:scalarwitness} gives the required matrices.

\section{Compactness of the represented family}\label{app:compactness}

Since ${\bm{U}}$ is invertible on $\mathcal E$, the weights, means, and entries of ${\bm{\Sigma}}$ are continuous functions of ${\bm{\eta}}$. By compactness of $\mathcal E$ and positivity of the weights and of the eigenvalues of ${\bm{\Sigma}}$, there exist $\pi_{\min}>0$, $M_0<\infty$ and $0<c_-\le c_+<\infty$ such that
\begin{equation}\label{eq:originalenvelope}
 \pi_j\ge\pi_{\min},\quad \|{\bm{\mu}}_j\|\le M_0,\quad
 c_-{\bm{I}}_p\preceq {\bm{\Sigma}}\preceq c_+{\bm{I}}_p.
\end{equation}

We must now verify that the auxiliary variables can also be bounded without excluding any of the mixtures under consideration. In view of \eqref{eq:witnessbounds} and ${\bm{0}}\preceq {\bm{M}}_j\preceq {\bm{I}}_p$, it remains to bound $a_{jh}$ and ${\bm{\Lambda}}_{jh}$. To this end, observe that $A_{jh}(r_j)$ is positive and continuous on $\mathcal E\times[D_{\max}^{-1},1]$. Denoting the smallest of the minima over the finitely many pairs by $A_{\min}>0$, we have $a_{jh}\ge A_{\min}$. From the first matrix inequality in \eqref{eq:exactlift}, we then obtain
\[
 \|{\bm{c}}_j\|\le\sqrt\beta,\qquad
 {\bm{0}}\preceq{\bm{\Lambda}}_{jh}\preceq(\beta/A_{\min}){\bm{I}}_p.
\]

To obtain an upper bound on $a_{jh}$ from the same inequality, we require a positive lower bound on the largest eigenvalue of ${\bm{\Lambda}}_{jh}$. By the second matrix inequality in \eqref{eq:exactlift}, and since $d_{jh}\ge D_0=\sqrt{4+\zeta}$,
\[
 \lambda_{\max}({\bm{\Lambda}}_{jh})
 \ge\|{\bm{\delta}}_{jh}-{\bm{c}}_j\|^2-\beta
 \ge(d_{jh}-\sqrt\beta)^2-\beta
 \ge D_0(D_0-2\sqrt\beta)>0.
\]

\noindent It follows from this eigenvalue bound and $a_{jh}{\bm{\Lambda}}_{jh}\preceq\beta {\bm{I}}_p$ that
\[
 a_{jh}\le\frac{\beta}{D_0(D_0-2\sqrt\beta)}.
\]

\noindent The bounds defining $\mathcal C$ can therefore be chosen to include every feasible choice of the auxiliary variables. By continuity of the functions in \eqref{eq:exactlift}, $\mathcal Z$ is closed in the compact set $\mathcal C$. Hence $\mathcal Z$ is compact, as is its image $\Theta$ under the continuous map ${\bm{z}}\mapsto{\bm{\theta}}({\bm{z}})$.

\section{Statistical proofs}\label{app:statistics}
\subsection{Uniform convergence and target identification}

For each ${\bm{\theta}}\in\Theta$, we obtain from \eqref{eq:originalenvelope} that
\[
 f_{\bm{\theta}}({\bm{x}})\le(2\pi c_-)^{-p/2},\qquad
 f_{\bm{\theta}}({\bm{x}})\ge\pi_{\min}(2\pi c_+)^{-p/2}
        \exp\bigl(-(\|{\bm{x}}\|+M_0)^2/(2c_-)\bigr).
\]

Write $\ell_{\bm{\theta}}=-\log f_{\bm{\theta}}$. By the preceding bounds, the losses $\ell_{\bm{\theta}}$ have an integrable envelope of the form $c_1+c_2\|{\bm{x}}\|^2$, and thus $R$ is continuous by dominated convergence. To obtain the uniform strong law, put
\[
 b_{{\bm{\theta}},r}({\bm{x}})=\sup_{{\bm{\vartheta}}\in\Theta:\|{\bm{\vartheta}}-{\bm{\theta}}\|<r}
             |\ell_{\bm{\vartheta}}({\bm{x}})-\ell_{\bm{\theta}}({\bm{x}})|.
\]
Since the loss is continuous in the parameter, we can take the supremum over a countable dense subset of $\{ {\bm{\vartheta}}\in\Theta:\|{\bm{\vartheta}}-{\bm{\theta}}\|<r\}$, and thus $b_{{\bm{\theta}},r}$ is measurable. By dominated convergence, for each $\epsilon>0$ we can choose $r_{\bm{\theta}}>0$ such that $\mathbb{P} b_{{\bm{\theta}},r_{\bm{\theta}}}<\epsilon$, where $\mathbb{P} b=\int_{\R^p} b({\bm{x}})\dd\mathbb{P}({\bm{x}})$. By compactness of $\Theta$, we can select from these balls a finite subcover with centres ${\bm{\theta}}_j$ and radii $r_j'$ and write $b_j=b_{{\bm{\theta}}_j,r_j'}$. If $\mathbb{P}_n$ is the empirical measure, then
\[
 U_n\le\max_j|(\mathbb{P}_n-\mathbb{P})\ell_{{\bm{\theta}}_j}|+
               \max_j(\mathbb{P}_n+\mathbb{P})b_j .
\]
The strong law of large numbers \citep[Theorem~5.17]{klenke2020} applied to the finitely many functions on the right gives $\limsup_n U_n\le2\epsilon$ almost surely. Taking $\epsilon$ through a countable sequence decreasing to zero proves \eqref{eq:ULLN}. Alternatively, \eqref{eq:ULLN} follows directly from \citet[Theorem~9.60]{shapiro2021}.

To verify measurability of $\mathcal A_n(\varepsilon)$, regard both the sample and $\varepsilon\ge0$ as arguments. Joint continuity of the empirical risk and compactness of $\Theta$ imply that the minimum empirical risk is continuous in the sample. Hence the graph of $\mathcal A_n(\varepsilon)$ is closed. For each compact $\mathcal F\subseteq\Theta$, the set of pairs of samples and tolerances for which $\mathcal A_n(\varepsilon)$ meets $\mathcal F$ is also closed. To see this, write $\mathcal A_n(\varepsilon;{\bm{x}})$ for the set obtained from the sample ${\bm{x}}=({\bm{x}}_1,\ldots,{\bm{x}}_n)$. Suppose that $({\bm{x}}^{(m)},\varepsilon_m)\to({\bm{x}},\varepsilon)$ and that, for each $m$, we can choose
\[
 {\bm{\theta}}_m\in\mathcal A_n(\varepsilon_m;{\bm{x}}^{(m)})\cap\mathcal F.
\]
\noindent By compactness of $\mathcal F$, there exists a subsequence ${\bm{\theta}}_{m_k}\to{\bm{\theta}}\in\mathcal F$. Since the graph is closed and
\[
 ({\bm{x}}^{(m_k)},\varepsilon_{m_k},{\bm{\theta}}_{m_k})
 \longrightarrow({\bm{x}},\varepsilon,{\bm{\theta}}),
\]
\noindent we have ${\bm{\theta}}\in\mathcal A_n(\varepsilon;{\bm{x}})\cap\mathcal F$, as required.

Each relatively open subset of $\Theta$ is a countable union of compact sets and its complement in $\Theta$ is compact. Thus the events that $\mathcal A_n(\varepsilon)$ meets an open set and that it is contained in that set are Borel. By taking finite covers from a countable base, we observe that these two types of events suffice for measurability with respect to the Hausdorff metric on nonempty compact subsets of $\Theta$.

Suppose now that $\mathbb{P}$ admits a density $p_0$ and that $\KL(p_0\Vert f_{{\bm{\theta}}_*})<\infty$ for some ${\bm{\theta}}_*\in\Theta$. The integrability of $\log(f_{{\bm{\theta}}_*}/f_{\bm{\theta}})$ under $\mathbb{P}$ follows from the integrable envelope for the losses. Upon writing $\log(p_0/f_{\bm{\theta}})=\log(p_0/f_{{\bm{\theta}}_*})+\log(f_{{\bm{\theta}}_*}/f_{\bm{\theta}})$ on the set where $p_0>0$ and integrating over $\R^p$ with respect to $\mathbb{P}$, we have
\[
 \KL(p_0\Vert f_{\bm{\theta}})
 =\KL(p_0\Vert f_{{\bm{\theta}}_*})+R({\bm{\theta}})-R({\bm{\theta}}_*).
\]
\noindent The divergence and the population risk therefore have the same minimisers.

If $p_0=f_{{\bm{\theta}}_0}$ for some ${\bm{\theta}}_0\in\Theta$, the minimum divergence is zero and is attained precisely at those ${\bm{\theta}}$ for which $f_{\bm{\theta}}=f_{{\bm{\theta}}_0}$ almost everywhere. We must now verify that the density determines the parameters up to a permutation of the components.

For each ${\bm{\xi}}\in\R^p$ and $s\in\R$, we condition on the component label under $f_{{\bm{\theta}}}$ and use the Gaussian moment generating function \citep[p.~465]{shapiro2021} to obtain
\[
 \mathbb{E}_{\bm{\theta}} e^{s {\bm{\xi}}^\top {\bm{X}}}
 =\exp(s^2{\bm{\xi}}^\top {\bm{\Sigma}}{\bm{\xi}}/2)\sum_{j=1}^{K}\pi_j\exp(s{\bm{\xi}}^\top{\bm{\mu}}_j).
\]

\noindent Since $\sum_{j=1}^K\pi_j=1$, we have, for $s>0$,
\[
 s\min_{j\in[K]} {\bm{\xi}}^\top{\bm{\mu}}_j
 \le \log\left\{\sum_{j=1}^K\pi_j\exp(s{\bm{\xi}}^\top{\bm{\mu}}_j)\right\}
 \le s\max_{j\in[K]} {\bm{\xi}}^\top{\bm{\mu}}_j.
\]
\noindent Both bounds are linear in $s$. Taking the logarithm of the moment generating function and dividing by $s^2/2$, we thus obtain, for each ${\bm{\xi}}\in\R^p$,
\[
 \lim_{s\to\infty}\frac{2}{s^2}\log\mathbb{E}_{\bm{\theta}} e^{s{\bm{\xi}}^\top {\bm{X}}}={\bm{\xi}}^\top {\bm{\Sigma}}{\bm{\xi}}.
\]

Suppose now that two parameter vectors yield the same density. By the preceding limit, their covariance matrices must have the same quadratic form for all ${\bm{\xi}}\in\R^p$ and are therefore equal. To identify the means and mixing proportions, let ${\bm{b}}_1,\ldots,{\bm{b}}_m$ be the distinct means occurring in either representation, and denote the difference between the two masses at ${\bm{b}}_j$ by $c_j$, assigning mass zero to a mean in the representation from which it is absent. Choose
\[ {\bm{\xi}}\notin\bigcup_{1\le j<h\le m}\{{\bm{x}}\in\R^p:{\bm{x}}^\top({\bm{b}}_j-{\bm{b}}_h)=0\}\]
and number the means so that ${\bm{\xi}}^\top {\bm{b}}_1<\cdots<{\bm{\xi}}^\top {\bm{b}}_m$. Such a choice is possible since a finite union of proper hyperplanes has Lebesgue measure zero. Cancelling the common Gaussian factor in the moment generating functions, we obtain
\[ 0=\sum_{j=1}^{m}c_j\exp(s{\bm{\xi}}^\top {\bm{b}}_j),\qquad c_m=-\sum_{j=1}^{m-1}c_j\exp\{s{\bm{\xi}}^\top({\bm{b}}_j-{\bm{b}}_m)\} \longrightarrow0\quad(s\to\infty),\]
and hence $c_m=0$. Repeating the calculation with $m-1,\ldots,1$ in place of $m$, we obtain $c_1=\cdots=c_m=0$. By \eqref{eq:separation}, $\|{\bm{U}}({\bm{\mu}}_j-{\bm{\mu}}_h)\|^2\ge4+\zeta$ for $j\ne h$. Hence no two means within either representation coincide, and the corresponding means and mixing proportions agree up to a permutation, as required.
\subsection{Proof of Theorem~\ref{thm:sets}}

To compare the two sets of approximate minimisers, observe that the excess risks satisfy
\[
 \left\|(R_n-\min_\Theta R_n)-(R-\min_\Theta R)\right\|_\infty
 \le U_n+\left|\min_\Theta R_n-\min_\Theta R\right|\le 2U_n,
\]
\noindent since the minimum risks differ by at most $U_n=\|R_n-R\|_\infty$. Thus, for each $\varepsilon\ge0$,
\[
 \mathcal A(\varepsilon-2U_n)\subseteq\mathcal A_n(\varepsilon)
 \subseteq\mathcal A(\varepsilon+2U_n),
\]
\noindent where $\mathcal A(\varepsilon-2U_n)$ is empty by convention if $\varepsilon<2U_n$.

We must now verify that $\omega(b)\to0$ as $b\downarrow0$. Otherwise, there exist $\epsilon>0$, $b_m\downarrow0$ and ${\bm{\theta}}_m\in\mathcal A(b_m)$ such that $\dist({\bm{\theta}}_m,\mathcal A)\ge\epsilon$ for each $m$. By compactness of $\Theta$, a subsequence converges to some ${\bm{\theta}}_*\in\Theta$. As $R({\bm{\theta}}_m)\le\min_\Theta R+b_m$, continuity of $R$ implies that ${\bm{\theta}}_*\in\mathcal A$, a contradiction. By the right-hand inclusion in the preceding display, $e(\mathcal A_n(\varepsilon_n),\mathcal A)\le\omega(\varepsilon_n+2U_n)$, and thus \eqref{eq:outer} follows from \eqref{eq:ULLN} and $\varepsilon_n\to0$.

On each sample path for which $\varepsilon_n\to0$ and $U_n/\varepsilon_n\to0$, we have $\varepsilon_n\ge2U_n$ for all sufficiently large $n$. For such $n$, the left-hand inclusion implies that $\mathcal A\subseteq\mathcal A_n(\varepsilon_n)$, and thus $e(\mathcal A,\mathcal A_n(\varepsilon_n))=0$. Together with \eqref{eq:outer}, this proves \eqref{eq:hausdorff}.

\Needspace{4\baselineskip}
Finally, suppose that all population minimisers agree up to a permutation of the labels. In the quotient space, the Hausdorff distance from $\mathcal A_n(0)$ to the singleton representing the population minimisers is the supremum of the distances from the exact empirical minimisers to that point. The Hausdorff convergence in the quotient space now follows from \eqref{eq:outer}, since taking the minimum over permutations can only reduce the distance.

\subsection{An example with two population maximisers but one empirical maximiser}\label{app:exact}

Consider translating a mixture of two equally weighted univariate Gaussian densities, each with unit variance. Let $\lambda\in[-1/4,1/4]$ denote the midpoint of the two means, which we take to be $\lambda-2$ and $\lambda+2$. Varying the midpoint gives a line segment in the coordinates of Section~\ref{sec:fitting}. Since translation leaves the separation and the odds bounds unchanged, the same certificate applies throughout the segment. Indeed, take $\beta=0.9$, $\zeta=0.01$, $r_j=0.3$, $\nu_j=M_j=1$, $c_j=0$, $a_{jh}=0.002$ and $\Lambda_{jh}=16$. In \eqref{eq:exactlift} the odds bound is $e^{-6.8}<0.002$, the two matrix conditions reduce to $0.032\le0.9$ and $16\le16.9$. The budget holds with equality, and separation requires $2.01+0.09+1/0.09\le16$.

Let $\mathbb{P}$ assign probability $1/2$ to each of $-0.1$ and $0.1$. Both possible observations lie between the two component means for every admissible $\lambda$. To see which translation each observation favours, write the mixture density at $x$ as $(2\pi)^{-1/2}\exp\{-2-(\lambda-x)^2/2\}\cosh\{2(\lambda-x)\}$. Apart from an additive constant independent of $\lambda$, the negative log likelihood is $h(\lambda-x)$, where
\[
 h(s)=s^2/2-\log\cosh(2s),\qquad
 h''(s)=1-4/\cosh^2(2s)<0\quad (|s|\le0.35).
\]
Since $|\lambda-x|\le0.35$, both $R$ and $R_n$ are strictly concave in $\lambda$ and can attain their minima only at the endpoints. By symmetry, both endpoints minimise $R$. We note that the corresponding sets of modes differ by a translation of $1/2$, so their Hausdorff distance is $1/2$.

For $x=0.1$, the losses at $\lambda=-1/4$ and $\lambda=1/4$ are, apart from the same constant, $h(0.35)$ and $h(0.15)$, respectively. Since $h$ is even and strictly concave on $[-0.35,0.35]$, we have $h(0.35)<h(0.15)$. For $x=-0.1$, the two losses are interchanged. Let $N_+$ denote the number of observations equal to $0.1$. Then
\[
 R_n(-1/4)-R_n(1/4)=\frac{2N_+-n}{n}\{h(0.35)-h(0.15)\}.
\]
\noindent Thus, for odd $n$, when the two counts cannot be equal, the empirical minimiser is unique and is given by $\lambda=-1/4$ if $N_+>n/2$ and $\lambda=1/4$ if $N_+<n/2$.

This example also illustrates why exact solutions of the subproblems need not yield a global maximum of the likelihood. Suppose that all observations equal $0.1$ and that we start at $\lambda=1/4$. Although $\lambda=-1/4$ gives a higher likelihood, the derivative of $R_n$ at $1/4$ is $h'(0.15)<0$. At this right endpoint, every feasible direction has a nonpositive $\lambda$-coordinate, and thus the directional derivative of $R_n$ is nonnegative. Since the gradients of $H_n(\cdot\mid{\bm{z}}_t)$ and $R_n$ agree at ${\bm{z}}_t$ by \eqref{eq:H} and the argument leading to \eqref{eq:EMbound}, the directional derivative of $H_n(\cdot\mid{\bm{z}}_t)$ there is also nonnegative in every feasible direction of the subproblem. Strong convexity then implies that the starting point is the unique solution of the subproblem.

\subsection{Continuity of the density and mode maps}

Let ${\bm{\theta}}_m\to{\bm{\theta}}$ in $\Theta$ and denote the modes of $f_{\bm{\theta}}$ by ${\bm{m}}_1,\dots,{\bm{m}}_K$. We may then choose disjoint open balls about these $K$ points. By \eqref{eq:curvature}, the derivative of $\nabla_{\bm{x}}\log f_{\bm{\theta}}({\bm{x}})$ with respect to ${\bm{x}}$ is nonsingular at each ${\bm{m}}_j$. Thus, applying the implicit function theorem \citep[Theorem~9.28]{rudin1976} in the ambient parameter coordinates, we obtain, for all sufficiently large $m$, a stationary point ${\bm{m}}_{j,m}$ of $f_{{\bm{\theta}}_m}$ in the $j$th ball such that ${\bm{m}}_{j,m}\to {\bm{m}}_j$. By continuity, the Hessian remains negative definite at each of these stationary points, and hence each is a mode for sufficiently large $m$. It follows from Theorem~\ref{thm:modes} that these are all the modes of $f_{{\bm{\theta}}_m}$, and thus
\[
 d_H(\mathcal M({\bm{\theta}}_m),\mathcal M({\bm{\theta}}))
 \le\max_{j\in[K]}\|{\bm{m}}_{j,m}-{\bm{m}}_j\|\to0 .
\]

Furthermore, $f_{{\bm{\theta}}_m}({\bm{x}})\to f_{\bm{\theta}}({\bm{x}})$ for each ${\bm{x}}$. Since $\min(f_{{\bm{\theta}}_m},f_{\bm{\theta}})$ is bounded above by $f_{\bm{\theta}}$, dominated convergence implies that
\[
 \|f_{{\bm{\theta}}_m}-f_{\bm{\theta}}\|_1
 =2-2\int_{\R^p}\min\{f_{{\bm{\theta}}_m}({\bm{x}}),f_{\bm{\theta}}({\bm{x}})\}\,\,\mathrm{d}{\bm{x}}\to0.
\]
\noindent Observe that both maps are invariant under permutations of the component labels.

Let $G$ denote either of the maps $G({\bm{\theta}})=f_{{\bm{\theta}}}$ and $G({\bm{\theta}})=\mathcal M({\bm{\theta}})$, and let $\omega_G(s)$ be the supremum of the distances between $G({\bm{\theta}})$ and $G({\bm{\vartheta}})$ over ${\bm{\theta}},{\bm{\vartheta}}\in\Theta$ such that $\|{\bm{\theta}}-{\bm{\vartheta}}\|\le s$. For nonempty and compact $\mathcal D,\mathcal H\subseteq\Theta$, each ${\bm{\theta}}\in \mathcal D$ has a nearest point in $\mathcal H$, and hence $e(G(\mathcal D),G(\mathcal H))\le\omega_G(e(\mathcal D,\mathcal H))$. By interchanging the roles of $\mathcal D$ and $\mathcal H$, we obtain the corresponding bound for the Hausdorff distance. Uniform continuity of $G$ on the compact parameter space gives $\omega_G(s)\to0$ as $s\downarrow0$.

\subsection{Proof of Corollary~\ref{cor:tolerance}}

By Theorem~\ref{thm:sets}, we can establish convergence in Hausdorff distance by choosing a positive tolerance tending to zero more slowly than $U_n$. The rate in probability for $U_n$ follows from \citet[Proposition~9.79]{shapiro2021}. We now give the additional argument required for the almost sure rate.

For ${\bm{\eta}}=({\bm{U}},{\bm{v}},{\bm{\alpha}})\in\mathcal E$, put $\ell_{{\bm{\eta}}}({\bm{x}})=-\log f_{{\bm{\theta}}({\bm{\eta}})}({\bm{x}})$ and ${\bm{y}}={\bm{U}}{\bm{x}}$. Differentiating with respect to the free coordinates, we obtain
\begin{align*}
 \frac{\partial\ell_{{\bm{\eta}}}({\bm{x}})}{\partial U_{ab}}
 &=\{y_a-T_a({\bm{y}})\}x_b-\frac{\mathbf 1\{a=b\}}{U_{aa}},
 &&1\le a\le b\le p,\\
 \nabla_{{\bm{v}}_j}\ell_{{\bm{\eta}}}({\bm{x}})
 &=\tau_j({\bm{y}})({\bm{v}}_j-{\bm{y}}),&&j\in[K],\\
 \frac{\partial\ell_{{\bm{\eta}}}({\bm{x}})}{\partial\alpha_j}
 &=\pi_j-\tau_j({\bm{y}}),&&j<K,
\end{align*}
\noindent where $T_a$ is the $a$th coordinate of ${\bm{T}}$ in \eqref{eq:posterior}. Since $\mathcal E$ is compact and the diagonal entries of ${\bm{U}}$ are bounded away from zero, both $|\ell_{{\bm{\eta}}}({\bm{x}})|$ and $\|\nabla_{{\bm{\eta}}}\ell_{{\bm{\eta}}}({\bm{x}})\|$ are bounded uniformly over $\mathcal E$ by $H({\bm{x}})=c(1+\|{\bm{x}}\|^2)$ for some finite $c$. By convexity of $\mathcal E$ and the mean value theorem,
\begin{equation}\label{eq:Lipschitz}
 |\ell_{{\bm{\eta}}}({\bm{x}})-\ell_{{\bm{\eta}}'}({\bm{x}})|
 \le H({\bm{x}})\|{\bm{\eta}}-{\bm{\eta}}'\|,\qquad {\bm{\eta}},{\bm{\eta}}'\in\mathcal E .
\end{equation}

To bound $U_n$, put
\[
 Z_n=\sup_{{\bm{\eta}}\in\mathcal E}
       \left|\sum_{i=1}^n\{\ell_{\bm{\eta}}({\bm{X}}_i)-\mathbb{E}\ell_{\bm{\eta}}({\bm{X}}_i)\}\right|,
\]
so that $U_n\le Z_n/n$, since the supremum defining $Z_n$ is taken over all of $\mathcal E$. By continuity in ${\bm{\eta}}$, we may take the supremum over a countable dense subset of $\mathcal E$. The fourth moment assumption gives $\mathbb{E} H({\bm{X}})^2<\infty$. Thus, by \eqref{eq:Lipschitz} and the compactness of $\mathcal E$, the hypotheses of \citet[Proposition~9.79]{shapiro2021} are satisfied, and the class $\{\ell_{{\bm{\eta}}}:{\bm{\eta}}\in\mathcal E\}$ is Donsker. Taking the supremum norm of the centred empirical process, we obtain
\[
 \frac{Z_n}{\sqrt n}
 =\sup_{{\bm{\eta}}\in\mathcal E}
 \left|\sqrt n\,(\mathbb{P}_n-\mathbb{P})\ell_{{\bm{\eta}}}\right|
 =O_{\mathbb{P}}(1),
\]
\noindent and thus $U_n=O_{\mathbb{P}}(n^{-1/2})$.

We now show that $\mathbb{E} Z_n^2=O(n)$. Write $\mathcal F_i=\sigma({\bm{X}}_1,\ldots,{\bm{X}}_i)$, with $\mathcal F_0$ trivial, and let $Z_n^{(i)}$ be obtained by replacing ${\bm{X}}_i$ by an independent copy ${\bm{X}}_i'$. By independence and the envelope bound,
\[
 \mathbb{E}(Z_n^{(i)}\mid\mathcal F_i)=\mathbb{E}(Z_n\mid\mathcal F_{i-1}),\qquad
 |Z_n-Z_n^{(i)}|\le H({\bm{X}}_i)+H({\bm{X}}_i').
\]
\noindent The martingale differences $D_i=\mathbb{E}(Z_n\mid\mathcal F_i)-\mathbb{E}(Z_n\mid\mathcal F_{i-1})$ are orthogonal in $\mathcal L^2$ and sum to $Z_n-\mathbb{E} Z_n$. Thus, by conditional Jensen's inequality \citep[Theorem~8.20]{klenke2020},
\[
 \mathrm{Var}(Z_n)
 =\sum_{i=1}^n \mathbb{E} D_i^2
 \le\sum_{i=1}^n\mathbb{E}\bigl(Z_n-Z_n^{(i)}\bigr)^2
 \le4n\,\mathbb{E} H({\bm{X}})^2,
\]
and therefore $(Z_n-\mathbb{E} Z_n)/\sqrt n=O_{\mathbb{P}}(1)$. Subtracting this quantity from $Z_n/\sqrt n=O_{\mathbb{P}}(1)$, we observe that the deterministic sequence $\mathbb{E} Z_n/\sqrt n$ is bounded. Consequently, for some $C<\infty$,
\begin{equation}\label{eq:Zmoment}
 \mathbb{E} Z_n^2=\mathrm{Var}(Z_n)+(\mathbb{E} Z_n)^2\le Cn .
\end{equation}

For each ${\bm{\eta}}$, the absolute values of the centred partial sums form a submartingale with respect to $\{\mathcal F_k\}$ \citep[Theorem~9.35(iii)]{klenke2020}. Since we may take the supremum over a countable set, the conditional expectation of the supremum dominates the supremum of the conditional expectations. Thus, $\{Z_k\}$ is a nonnegative submartingale. By Doob's maximal inequality \citep[Theorem~11.2(ii)]{klenke2020} and \eqref{eq:Zmoment}, we have $\mathbb{E}\max_{k\le N} Z_k^2\le4CN$. Then, by applying Markov's inequality to the maximum of the squares, we obtain, for $\epsilon>0$ and $j\ge1$,
\[
 \mathbb{P}\left\{\max_{k\le2^{j+1}}Z_k>
                 \epsilon j\,2^{j/2}\right\}
 \le \frac{\mathbb{E}\max_{k\le2^{j+1}} Z_k^2}{\epsilon^2 j^2 2^j}
 \le \frac{8C}{\epsilon^2 j^2}.
\]

Since this probability bound is summable in $j$, the first Borel--Cantelli lemma \citep[Theorem~2.7(i)]{klenke2020} for a countable sequence of positive values of $\epsilon$ decreasing to zero gives
\[
 \max_{k\le2^{j+1}} Z_k=o_{\mathrm{a.s.}}(j2^{j/2}).
\]
For $2^j\le n<2^{j+1}$ we thus have $Z_n=o_{\mathrm{a.s.}}(\sqrt n\log(en))$. Since $U_n\le Z_n/n$, the choice $\varepsilon_n=\log(en)/\sqrt n$ gives $U_n/\varepsilon_n\to0$ almost surely. The conclusion \eqref{eq:hausdorff} then follows from Theorem~\ref{thm:sets}.

\section{Inner bounds and algorithmic convergence}\label{app:algorithm}
\subsection{Validity and continuity of the inner constraints}

At the current iterate, put $d_t=\|{\bm{\delta}}_t\|$, ${\bm{e}}_t={\bm{\delta}}_t/d_t$ and $b_t=d_t-r_t>0$. The tangent inequality for $s\mapsto s^2/2$ at $b_t$ gives
\[
 \|{\bm{\delta}}\|^2/2-r\|{\bm{\delta}}\|
       =\tfrac12(\|{\bm{\delta}}\|-r)^2-\tfrac12r^2
       \ge b_t(\|{\bm{\delta}}\|-r)-b_t^2/2-r^2/2.
\]

\noindent Since ${\bm{e}}_t^\top{\bm{\delta}}\le\|{\bm{\delta}}\|$ and $b_t>0$, the right-hand side is at least $L_t({\bm{\delta}},r)$. The bound $L_t$ is concave and agrees with the original expression in value and gradient at $({\bm{\delta}}_t,r_t)$. For the matrix-product bound, we expand \eqref{eq:matrixmajorant} to obtain
\[
 \mathcal U_t(a,{\bm{\Lambda}})-a{\bm{\Lambda}}
  =\frac14\left\{\sqrt\kappa(a-a_t){\bm{I}}_p-
                 \frac{{\bm{\Lambda}}-{\bm{\Lambda}}_t}{\sqrt\kappa}\right\}^2\succeq{\bm{0}}.
\]

\noindent Both the square on the right and its first derivative vanish at the current point. To verify matrix convexity, observe that for symmetric matrices ${\bm{L}}$ and ${\bm{M}}$ and $0\le s\le1$,
\[
 s{\bm{L}}^2+(1-s){\bm{M}}^2-\{s{\bm{L}}+(1-s){\bm{M}}\}^2=s(1-s)({\bm{L}}-{\bm{M}})^2\succeq{\bm{0}}.
\]
Applying this identity to the affine matrix being squared in \eqref{eq:matrixmajorant} proves matrix convexity of $\mathcal U_t$. Similarly, the outer products of affine vectors in \eqref{eq:exactlift} are matrix convex.

For the separation ratio, we apply Young's inequality $xy\le(x^2+y^2)/2$ with $x=\nu/(\sqrt{\nu_t}r_t)$ and $y=\sqrt{\nu_t}r_t/r^2$ to obtain
\[
 \frac{\nu}{r^2}\le
 \frac{\nu^2}{2\nu_t r_t^2}
       +\frac{\nu_t r_t^2}{2r^4}.
\]

\noindent This upper bound is convex for $\nu\ge1$ and $r>0$ and agrees with the separation ratio in value and gradient at $(\nu_t,r_t)$. We note that the bounds for the posterior odds, matrix product, and separation ratio vary continuously with the current iterate, since $d_t$ and $r_t$ are bounded away from zero and $\nu_t\ge1$.
\subsection{An explicit curvature bound for the local budgets}

We take derivatives with respect to ${\bm{\xi}}=({\bm{\delta}},\Delta\alpha,{\bm{M}})$ and use the product norm of Section~\ref{sec:algorithm}. Write $\varphi=e^\ell b$, where
\[
 \ell=\Delta\alpha-\|{\bm{\delta}}\|^2/2+\sqrt q\|{\bm{\delta}}\|,\qquad
 b={\bm{\delta}}^\top({\bm{I}}_p-{\bm{M}}){\bm{\delta}}.
\]

\noindent With a displacement trust radius of $\varrho$, every permitted segment satisfies $\|{\bm{\delta}}\|\ge d_*=D_0-\varrho>0$. Choose $D$ and $(\Delta\alpha)_{\max}$ as upper bounds for $\|{\bm{\delta}}\|$ and $\Delta\alpha$, respectively, on these segments, and set
\[
 A_*=\exp((\Delta\alpha)_{\max}+q/2),\quad
 G=\sqrt{1+(D+\sqrt q)^2},\quad H=1+\sqrt q/d_*.
\]

\noindent Here and below, we measure Hessians in the operator norm induced by the product norm. These constants bound $e^\ell$, $\|\nabla\ell\|$ and $\|\nabla^2\ell\|$, respectively. Since ${\bm{0}}\preceq {\bm{M}}\preceq {\bm{I}}_p$, the quadratic factor satisfies
\[
 |b|\le D^2,\qquad
 \|\nabla b\|\le B_1=\sqrt{4D^2+D^4},\qquad
 \|\nabla^2 b\|\le B_2=2+2D.
\]

Indeed, by writing ${\bm{e}}={\bm{\delta}}/\|{\bm{\delta}}\|$, we have $\nabla^2_{{\bm{\delta}}{\bm{\delta}}}\ell=-{\bm{I}}_p+\sqrt q({\bm{I}}_p-{\bm{e}}{\bm{e}}^\top)/\|{\bm{\delta}}\|$. For a unit direction ${\bm{u}}=({\bm{x}},s,{\bm{N}})$ in the product norm,
\[
 \ip{\nabla b}{{\bm{u}}}=2{\bm{x}}^\top({\bm{I}}_p-{\bm{M}}){\bm{\delta}}-{\bm{\delta}}^\top {\bm{N}}{\bm{\delta}},\qquad
 \nabla^2 b[{\bm{u}},{\bm{u}}]=2{\bm{x}}^\top({\bm{I}}_p-{\bm{M}}){\bm{x}}-4{\bm{x}}^\top {\bm{N}}{\bm{\delta}}.
\]
\noindent By the Cauchy--Schwarz inequality and $\|{\bm{x}}\|^2+\|{\bm{N}}\|_F^2\le1$, we have
\[
 \bigl|\ip{\nabla b}{{\bm{u}}}\bigr|
 \le 2D\|{\bm{x}}\|+D^2\|{\bm{N}}\|_F
 \le \sqrt{4D^2+D^4}=B_1.
\]
\noindent Further, since $2\|{\bm{x}}\|\|{\bm{N}}\|_F\le1$,
\[
 \bigl|\nabla^2 b[{\bm{u}},{\bm{u}}]\bigr|
 \le 2\|{\bm{x}}\|^2+4D\|{\bm{x}}\|\|{\bm{N}}\|_F
 \le 2+2D=B_2.
\]
\noindent Thus, by symmetry of the Hessian and upon taking suprema over the unit directions, we obtain the asserted bounds on $\|\nabla b\|$ and $\|\nabla^2 b\|$, respectively. Since
\[
 \nabla^2\varphi[{\bm{u}},{\bm{u}}]=e^\ell\left[b\{(\ip{\nabla\ell}{{\bm{u}}})^2+\nabla^2\ell[{\bm{u}},{\bm{u}}]\}
                   +2\ip{\nabla\ell}{{\bm{u}}}\ip{\nabla b}{{\bm{u}}}+\nabla^2 b[{\bm{u}},{\bm{u}}]\right],
\]
we thus obtain
\begin{equation}\label{eq:Lh}
 L_{\varphi}=A_*\{D^2(G^2+H)+2GB_1+B_2\}
 \ge\|\nabla^2\varphi\|.
\end{equation}

Taylor's theorem gives $\varphi\le\widehat{\varphi}$ along each permitted segment. We can retain exponential decay of the curvature bound with separation by also imposing $|\Delta\alpha-(\Delta\alpha)_t|\le\varrho_{{\bm{\alpha}}}$ for a fixed $\varrho_{{\bm{\alpha}}}>0$ and by setting
\[
 d_-=d_t-\varrho,\quad d_+=d_t+\varrho,\quad
 d_c=\min\bigl(d_+,\max(d_-,\sqrt q)\bigr).
\]

In \eqref{eq:Lh}, take $D=d_+$ and $d_*=d_-$, with
\[
 A_*=\exp\bigl((\Delta\alpha)_t+\varrho_{{\bm{\alpha}}}-d_c^2/2+\sqrt q\,d_c\bigr).
\]

\noindent Since $d_c$ maximises $-d^2/2+\sqrt q\,d$ over $[d_-,d_+]$, $A_*$ bounds $e^\ell$ on the entire trust region. The bound $L_{\varphi}$ in \eqref{eq:Lh} is continuous in the current iterate and bounded on $\mathcal Z$. For any fixed $c>0$, we may replace $L_\varphi$ by $\max\{c,L_\varphi\}$. The resulting bound is continuous, is at least $c$ and still dominates the operator norm of the Hessian throughout the permitted segment.
\subsection{Proof of Theorem~\ref{thm:MM}}

For any ${\bm{z}}\in\mathcal Z$, the set $\mathcal K({\bm{z}})$ contains ${\bm{z}}$ and is a closed subset of the compact set $\mathcal C$, and thus is nonempty and compact. By strong convexity of the objective and convexity of the feasible set, the minimiser of $H_n(\cdot\mid {\bm{z}})$ over $\mathcal K({\bm{z}})$ is unique. Denote this minimiser by $\mathcal T_n({\bm{z}})$ and put
\[
 \Delta_n({\bm{z}})=R_n({\bm{z}})-\min_{{\bm{u}}\in\mathcal K({\bm{z}})}H_n({\bm{u}}\mid {\bm{z}})\ge0.
\]

Let ${\bm{u}}\in\mathcal K({\bm{z}}_t)$ and ${\bm{w}}=(1-\lambda){\bm{z}}_t+\lambda {\bm{u}}$, with $0<\lambda\le1$. By \eqref{eq:EMbound} and strong convexity,
\begin{equation}\label{eq:trialdecrease}
\begin{aligned}
 R_n({\bm{w}})&\le H_n({\bm{w}}\mid {\bm{z}}_t)-\tfrac\chi2\lambda^2\|{\bm{u}}-{\bm{z}}_t\|^2\\
 &\le(1-\lambda)R_n({\bm{z}}_t)+\lambda H_n({\bm{u}}\mid {\bm{z}}_t)
 -\tfrac\chi2\{\lambda(1-\lambda)+\lambda^2\}\|{\bm{u}}-{\bm{z}}_t\|^2.
\end{aligned}
\end{equation}
In particular, taking ${\bm{u}}={\bm{u}}_t=\mathcal T_n({\bm{z}}_t)$ and $\lambda=\lambda_t$ gives
\begin{equation}\label{eq:suffdecrease}
 R_n({\bm{z}}_t)-R_n({\bm{z}}_{t+1})
 \ge\lambda_t\left\{\Delta_n({\bm{z}}_t)+
                         \frac\chi2\|{\bm{u}}_t-{\bm{z}}_t\|^2\right\}.
\end{equation}

Since $\mathcal K({\bm{z}}_t)$ is convex and contains both ${\bm{z}}_t$ and ${\bm{u}}_t$, we have ${\bm{z}}_{t+1}\in\mathcal K({\bm{z}}_t)\subseteq\mathcal Z$. By \eqref{eq:suffdecrease}, the sequence of empirical risks is nonincreasing and bounded below by the minimum of $R_n$ on $\mathcal Z$. Upon summing \eqref{eq:suffdecrease} over $t$ and using $\lambda_t\ge\lambda_{\min}>0$, we obtain $\Delta_n({\bm{z}}_t)\to0$ and $\sum_{t=0}^{\infty}\|{\bm{u}}_t-{\bm{z}}_t\|^2<\infty$. Since $\|{\bm{z}}_{t+1}-{\bm{z}}_t\|=\lambda_t\|{\bm{u}}_t-{\bm{z}}_t\|$ and $\lambda_t\le1$, it follows that $\|{\bm{z}}_{t+1}-{\bm{z}}_t\|\to0$.

Let ${\bm{z}}$ be any accumulation point of the sequence of iterates. We now show that $\mathcal T_n({\bm{z}})={\bm{z}}$. To this end, consider any sequence ${\bm{z}}_m\to {\bm{z}}$ in $\mathcal Z$. The graph of $\mathcal K$ is closed by continuity of the inner restrictions. To establish continuity of the minimiser, we must also show that each ${\bm{u}}\in\mathcal K({\bm{z}})$ can be approximated by points in $\mathcal K({\bm{z}}_m)$.

Take the direction ${\bm{d}}$ in \eqref{eq:CQ}. Then, for all sufficiently small $s>0$, we have ${\bm{z}}+s{\bm{d}}\in\mathcal C$. By first-order agreement and \eqref{eq:CQ}, each scalar inner constraint that is active at ${\bm{z}}$ is satisfied strictly at ${\bm{z}}+s{\bm{d}}$. For each active matrix constraint, choose an orthonormal basis beginning with the columns of ${\bm{E}}_k$. In this basis, the corresponding inner residual at ${\bm{z}}+s{\bm{d}}$ has blocks
\[
 \begin{pmatrix}
 s {\bm{E}}_k^\top \partial_{\bm{d}} {\bm{G}}_k({\bm{z}}){\bm{E}}_k+o(s)& O(s)\\
 O(s)&-{\bm{A}}+O(s)
 \end{pmatrix}
\]
with ${\bm{A}}$ positive definite on the orthogonal complement. By \eqref{eq:CQ}, the coefficient of $s$ in the first diagonal block is negative definite. If the orthogonal complement is nontrivial, the second diagonal block is negative definite for sufficiently small $s>0$, and taking its Schur complement adds a term of order at most $s^2$ to the first block. Thus, the residual is negative definite for sufficiently small $s>0$, with or without the second block. The scalar and matrix inequalities in \eqref{eq:innerodds}, \eqref{eq:innersep}, \eqref{eq:innermat1}, \eqref{eq:innermat2} and, when imposed, \eqref{eq:innerbudget} that are inactive at ${\bm{z}}$ remain strict for all sufficiently small $s>0$ by continuity. Strict feasibility also holds for \eqref{eq:trust} and \eqref{eq:logtrust} whenever they are imposed, since the changes in the mean differences and log odds at ${\bm{z}}$ are zero and the radii are positive. By moving a sufficiently small distance from ${\bm{z}}+s{\bm{d}}$ towards a point in the relative interior of $\mathcal C$, we obtain a point ${\bm{p}}$ in the relative interior of $\mathcal C$ at which all these inequalities remain strict.

Fix ${\bm{u}}\in\mathcal K({\bm{z}})$ and let $0<\epsilon<1$. The point $(1-\epsilon){\bm{u}}+\epsilon {\bm{p}}$ lies in $\mathcal C$ and, by convexity, satisfies the additional inequalities strictly at ${\bm{z}}$. By continuity, for each fixed $\epsilon$, it belongs to $\mathcal K({\bm{z}}_m)$ for all sufficiently large $m$. By taking $\epsilon=1/j$ for $j\ge2$ and choosing successively larger indices beyond which the corresponding points remain feasible, we can construct a sequence ${\bm{u}}_m\in\mathcal K({\bm{z}}_m)$ converging to ${\bm{u}}$.

Now take any convergent subsequence of $\mathcal T_n({\bm{z}}_m)$. Its limit belongs to $\mathcal K({\bm{z}})$ by the closed graph property. Passing to the limit along this subsequence in
\[
 H_n(\mathcal T_n({\bm{z}}_m)\mid {\bm{z}}_m)\le H_n({\bm{u}}_m\mid {\bm{z}}_m)
\]
shows that the limit point minimises $H_n(\cdot\mid {\bm{z}})$ over $\mathcal K({\bm{z}})$, since ${\bm{u}}$ was arbitrary. By compactness of $\mathcal C$ and uniqueness of the minimiser, $\mathcal T_n({\bm{z}}_m)\to\mathcal T_n({\bm{z}})$. It follows by continuity of $R_n$ and $H_n$ that $\Delta_n({\bm{z}}_m)\to\Delta_n({\bm{z}})$. Since $\Delta_n({\bm{z}}_t)\to0$, we have $\Delta_n({\bm{z}})=0$ on taking a subsequence of iterates converging to ${\bm{z}}$. Thus, ${\bm{z}}$ is itself the unique minimiser and hence $\mathcal T_n({\bm{z}})={\bm{z}}$.

We note that the point ${\bm{p}}$ constructed above lies in the relative interior of $\mathcal C$ and satisfies the scalar and matrix inner inequalities strictly. The convex subproblem at ${\bm{z}}$ therefore satisfies Slater's condition \citep[Section~5.9.1]{boyd2004}. Applying the Lagrange multiplier theorem (see, e.g., \citealp[Section~5.9.2]{boyd2004}), we obtain the KKT conditions at the subproblem minimiser ${\bm{z}}$.

At this fixed point, the trust constraints are inactive, the gradient of the quadratic penalty in \eqref{eq:H} vanishes, and the objective and remaining constraints agree in value and first derivative with those of the original constrained problem. To express the resulting conditions, we write $N_{\mathcal C}({\bm{z}})=\{{\bm{w}}:\ip{{\bm{w}}}{{\bm{u}}-{\bm{z}}}\le0\ \text{for all }{\bm{u}}\in\mathcal C\}$ for the normal cone to $\mathcal C$ at ${\bm{z}}$. Further, let $\mathcal L_k^*$ denote the adjoint of the linear map ${\bm{d}}\mapsto\partial_{\bm{d}} {\bm{G}}_k({\bm{z}})$, with respect to the trace inner product on matrices. With scalar multipliers $\lambda_i\ge0$, matrix multipliers ${\bm{Y}}_k\succeq{\bm{0}}$ and ${\bm{w}}\in N_{\mathcal C}({\bm{z}})$, the stationarity and complementarity conditions for the original problem are
\[
 0=\nabla R_n({\bm{z}})+\sum_{i\in\mathcal I}\lambda_i\nabla g_i({\bm{z}})
       +\sum_{k\in\mathcal J}\mathcal L_k^*({\bm{Y}}_k)+{\bm{w}},
 \quad
 \lambda_i g_i({\bm{z}})=0,\quad
 \ip{{\bm{Y}}_k}{{\bm{G}}_k({\bm{z}})}=0.
\]

We have thus established that each accumulation point is an element of $\mathcal S_n$. If $\dist({\bm{z}}_t,\mathcal S_n)$ did not converge to zero, there would exist a subsequence bounded away from $\mathcal S_n$. By compactness of $\mathcal Z$, such a subsequence would have an accumulation point outside $\mathcal S_n$, which is a contradiction.

To verify connectedness, suppose that the set of accumulation points is the union of two disjoint nonempty compact sets. These sets admit open neighbourhoods separated by a positive distance. By compactness of $\mathcal Z$, all but finitely many of the ${\bm{z}}_t$ lie in the union of the two neighbourhoods. Since each neighbourhood contains infinitely many iterates, there must be infinitely many pairs of successive iterates in different neighbourhoods. The positive distance between the two neighbourhoods then contradicts $\|{\bm{z}}_{t+1}-{\bm{z}}_t\|\to0$. Since the sequence of empirical risks converges, continuity of $R_n$ implies that it takes the same value at each accumulation point. In particular, if the stationary points at this value of $R_n$ are isolated, the connected set of accumulation points consists of a single point and the sequence converges. Finally, $\mathcal Z$ is closed, and thus Theorem~\ref{thm:modes} applies to each iterate and to each accumulation point of the sequence.

For an inexact solution ${\bm{u}}_t\in\mathcal K({\bm{z}}_t)$, let $b'_t=R_n({\bm{z}}_t)-H_n({\bm{u}}_t\mid {\bm{z}}_t)$. Under the descent and accuracy requirements of Section~\ref{sec:algorithm}, $b'_t\ge0$ and $0\le\Delta_n({\bm{z}}_t)-b'_t\le\upsilon_t$. Upon taking ${\bm{u}}={\bm{u}}_t$ and $\lambda=\lambda_t$ in \eqref{eq:trialdecrease}, we obtain \eqref{eq:suffdecrease} with $b'_t$ in place of $\Delta_n({\bm{z}}_t)$. Summing over $t$ gives $b'_t\to0$ and $\|{\bm{u}}_t-{\bm{z}}_t\|\to0$. Since $\upsilon_t\to0$, we also have $\Delta_n({\bm{z}}_t)\to0$. Thus, we again have $\|{\bm{z}}_{t+1}-{\bm{z}}_t\|\to0$. At each accumulation point ${\bm{z}}$, the continuity of $\Delta_n$ established above gives $\Delta_n({\bm{z}})=0$, so that ${\bm{z}}=\mathcal T_n({\bm{z}})$. The KKT argument at a fixed point and the connectedness argument based on the vanishing distances between successive iterates now apply without change.

\subsection{Stationarity under projection}\label{app:projection}\label{app:projectionExample}

In constrained optimisation, the stationarity conditions depend on the feasible set \citep[Section~3.7]{lange2016}. To see why the projection of a stationary point need not be stationary for the projected problem, consider minimising $-x$ jointly over the pairs $(x,m)$ in
\[
 \{(x,m):-1\le x\le1,\quad0\le m\le1,\quad x(1-m)\le0\}.
\]

At $(x,m)=(0,0)$, the gradient of $x(1-m)$ is $(1,0)^\top$, and thus we satisfy the KKT conditions by setting the multiplier of this constraint to one and all other multipliers to zero. Furthermore, the direction $(-1,1)^\top$ strictly decreases the two active constraint functions $x(1-m)$ and $-m$.

Since $m=1$ is feasible for each $x\in[-1,1]$, the projection of the feasible set onto the $x$-axis is the whole interval $[-1,1]$. The projected problem is therefore to minimise $-x$ over $-1\le x\le1$. Increasing $x$ from zero decreases $-x$, and thus zero is not stationary for the projected problem. In the joint problem, however, even an arbitrarily small increase in $x$ from zero requires a change in $m$ from zero to one. Thus, a descent direction in the projected problem need not correspond to a feasible direction at the given point in the joint problem.

\section*{Data and code availability}
The data, R code, and fitted mixtures for the simulations and the analysis of the \texttt{iris} data are available at \url{https://github.com/hiendn/gaussian-mixture-modes}.

\section*{Funding}
This work was supported by the Australian Research Council through Discovery Projects DP230100905 and DP250100860. The funder had no role in the design of the study, the collection, analysis, or interpretation of the data, the writing of the manuscript, or the decision to submit it for publication.

\section*{Declaration of competing interest}
The author declares no competing interests.

\section*{Declaration of generative AI and AI-assisted technologies in the manuscript preparation process}
The author used ChatGPT to assist with drafting the manuscript, checking the mathematical arguments and numerical calculations, and preparing the \LaTeX{} source and the code for Section~\ref{sec:simulations}. The author reviewed and edited the material and takes full responsibility for the contents of this article.

\begingroup
\setstretch{1.06}
\renewcommand*{\backref}[1]{}
\renewcommand*{\backrefalt}[4]{\ifcase#1\or\space{\small(Cited on page~#2.)}\else\space{\small(Cited on pages~#2.)}\fi}
\setlength{\bibsep}{5pt plus 1pt minus 1pt}

\endgroup

\end{document}